\documentclass[preprint,12pt,authoryear]{elsarticle}
\usepackage[utf8]{inputenc}

\usepackage{amssymb}
\usepackage{amsmath}
\usepackage{amsthm}
\newtheorem{result}{Result}
\newtheorem{example}{Example}

\usepackage{algorithm}
\usepackage{xcolor}
\usepackage{algorithmicx}
\usepackage{algpseudocode}
\usepackage{comment}
\usepackage{booktabs}
\usepackage{subcaption}
\allowdisplaybreaks
\usepackage{csquotes}
\usepackage{multirow}
\usepackage{adjustbox}
\usepackage{mathrsfs}
\usepackage{mdframed}
\usepackage{lmodern}
\usepackage{tikz}
\usetikzlibrary{arrows.meta, positioning, shapes.arrows, fit, backgrounds}

\usepackage{booktabs, makecell}

    \usepackage[flushleft]{threeparttable}
\usepackage{graphicx}
\usepackage{pgfplots}
\pgfplotsset{compat=1.18}
\usepgfplotslibrary{groupplots}

\usepackage[normalem]{ulem}
\useunder{\uline}{\ul}{}
\usepackage{xcolor}
\newcommand{\rev}[1]{{\color{black}#1}}
\usepackage[left=2.5cm, right=2.5cm, top=4cm, bottom=3cm, footskip=0.5cm]{geometry}

\definecolor{colA}{RGB}{15, 110, 86}
\definecolor{colABg}{RGB}{225, 245, 238}
\definecolor{colB}{RGB}{99, 56, 6}
\definecolor{colBBg}{RGB}{250, 238, 218}
\definecolor{remarkbg}{RGB}{245, 244, 240}
\definecolor{remarkborder}{RGB}{180, 178, 169}

\algnewcommand\algorithmicforeach{\textbf{for each}}
\algdef{SE}[FOREACH]{ForEach}{EndForEach}[1]
  {\algorithmicforeach\ #1\ \textbf{do}}
  {\algorithmicend\ \algorithmicforeach}

\algnewcommand{\LineComment}[1]{\State \(\triangleright\) \textit{#1}}
\usepackage{subcaption}
\usetikzlibrary{shapes.geometric}
\usetikzlibrary{patterns}

\newmdenv[
  backgroundcolor  = remarkbg,
  linecolor        = remarkborder,
  linewidth        = 0.6pt,
  innerleftmargin  = 10pt,
  innerrightmargin = 10pt,
  innertopmargin   = 8pt,
  innerbottommargin= 8pt,
  skipabove        = 8pt,
  skipbelow        = 0pt,
]{remarkbox}

\journal{ }

\begin{document}

\begin{frontmatter}

\title{A consolidation-based heuristic for\\the Scheduled Service Hub Network Design Problem}
\date{ }

\author[1] {Krissada  Tundulyasaree \corref{cor1}%
}
\author[2]{Rolf N. van Lieshout}
\author[1]{Layla Martin}

\address[1]{Operations, Planning, Accounting and Control, Eindhoven University of Technology}
\address[2]{Department of Information and Computing Sciences,
       Utrecht University}
\cortext[cor1]{Corresponding author: k.tundulyasaree@tue.nl}

\begin{abstract}

Hub network design enables consolidation and economies of scale, but realizing these benefits requires coordinating freight flows across space and time. This paper studies an intermodal scheduled service hub network design problem in which a carrier determines which railway stations to upgrade as hubs and then schedules truck and train services, subject to commodity ready times, due times, and vehicle capacities. To solve large-scale instances, we develop a \rev{consolidation-based Adaptive Large Neighborhood Search (ALNS)}. A savings-based \rev{constructive heuristic} selects stations to upgrade, while \rev{destroy and repair operators} refines routing and consolidation decisions. \rev{Our heuristic} relies on a new consolidation-based labeling algorithm that sequentially inserts commodities while tracking feasible vehicle consolidations and their departure time intervals, without constructing a time-expanded network. 
\rev{A group-path on commodity-path structure ensures} that inserting a new commodity does not violate the timing feasibility of existing consolidations.
Computationally, the proposed algorithm matches the solutions obtained by a commercial solver using a time-expanded formulation on small instances within seconds. For large instances with up to 5,000 commodities and 480 time periods, the heuristic improves the best feasible solutions found by the solver by up to 38.8\% within minutes. In contrast, the solver frequently fails to find a feasible solution within six hours. The results show that ignoring vehicle scheduling overestimates the transportation savings from hub consolidation, leading to unnecessary station upgrades and higher total costs by 0.8--0.9\% on average and up to 9\% under tight time windows. These findings highlight the value of integrating hub location and vehicle scheduling decisions for cost-efficient freight transportation.
\end{abstract}


\end{frontmatter}

\section{Introduction}

Less-than-truckload carriers consolidate commodities from multiple shippers at hubs and transport them using shared high-capacity vehicles to achieve economies of scale. 
For example, in an intermodal freight transport system, trucks transport commodities to upgraded rail stations, and trains carry consolidated flows between stations. However, consolidation comes with a price. Terminal operations add delays and costs, and routing through hubs adds detours. Both increase transit times and make it more difficult to meet delivery deadlines. Furthermore, a station can operate as a hub only if the carrier invests in the necessary infrastructure and other resources. Hub location decisions are also important in practice. For example, SF Express, one of China's largest logistics service providers, developed a heuristic algorithm to determine which local hubs should receive additional sorting capacity for its same-day intracity delivery network \citep{huang2026sf}.

Hub network design problems typically do not explicitly consider vehicle scheduling, as these decisions are addressed at different planning levels \citep{STEADIESEIFI20141}. At the strategic level, carriers decide where to invest in infrastructure, including which terminals to operate as hubs. This is known as the hub location problem \citep{Campbell2012}. At the tactical level, carriers determine transportation services, frequencies, and schedules to use the infrastructure efficiently. This is known as the service network design problem (SNDP) \citep{crainic2021service}. As a result, many hub location models consider a planning period without explicitly accounting for individual vehicles and their schedules \citep{alumur2021perspectives,basallo2021planning}. Classical hub location models capture consolidation benefits in static networks through cost discounts or flow-dependent cost functions \citep{alumur2021perspectives}. 

These models implicitly assume that commodities can share vehicles on the same link regardless of their departure times. However, when delivery deadlines must be met, commodities can share a vehicle only if they are available at the same hub at the same time and can still reach their destinations before their due times. When commodities are distributed across different time periods, vehicle utilization may be lower than static models predict, increasing transportation costs. Consequently, hub network design models that do not explicitly consider vehicle scheduling may overestimate consolidation savings and lead to unnecessary station upgrades. This observation raises two research questions\rev{: (i) how much excluding vehicle scheduling from hub network design increases total costs, and (ii) how this cost depends on the flexibility of commodity time windows.}

Although time plays an important role in consolidation and service performance, relatively few hub network design studies consider vehicle scheduling and commodity synchronization at hubs \citep{alumur2021perspectives,basallo2021planning}.
Time-definite hub location models typically account for service requirements by limiting the travel distance of each origin-destination (OD) pair \citep{Campbell2009} or determining truck release times at demand nodes \citep{Yaman2012}. However, these models do not explicitly determine individual vehicle departure times or which commodities can share a vehicle. A limited number of studies address this issue by synchronizing commodity flows with vehicle departures, allowing consolidation only when commodities are available at the same hub at the same time. These studies fall into two groups. The first extends hub location models to incorporate commodity scheduling \citep{Masaeli2018} and inventory holding at hubs with delivery deadlines \citep{Shah2025}. The second integrates hub-related decisions into scheduled SNDP (SSNDP), including hub location \citep{elbert2023combined}, terminal resource acquisition \citep{belieres2026scheduled}, and customer selection under uncertain commodity volumes \citep{li2026demand}.

These studies leave two important research gaps. 
\begin{enumerate}
\item First, existing approaches rely on mathematical programming formulations based on time-expanded networks, solved either directly using commercial solvers \citep{Masaeli2018,elbert2023combined} or through matheuristics \citep{Shah2025,belieres2026scheduled,li2026demand}. As the size of a time-expanded formulation increases with the number of time periods and commodities, computational tractability becomes a challenge, particularly when using fine time discretizations \citep{boland2019price}. For example, the largest reported instances include 1,637 commodities over 28 periods \citep{li2026demand} and 500 commodities over 48 periods \citep{belieres2026scheduled}. \citet{elbert2023combined} also highlight the need for a dedicated heuristic to address larger instances. Moreover, coarse time discretization can lead to a deterioration in solution quality of up to 20\% compared with a continuous-time formulation \citep{boland2019price}. \rev{Thus, we still need a method that delivers high-quality solutions for large-scale instances without using time discretization.}

\item Second, existing studies have not explicitly quantified the cost of excluding vehicle scheduling from hub network design. Although \citet{elbert2023combined} and \citet{li2026demand} examine the benefits of integrated planning, their comparisons differ in cost structure and customer selection, respectively. Consequently, the observed cost differences cannot be attributed solely to the temporal dimension. Similarly, \citet{Masaeli2018} show that models without explicit scheduling may select different hub locations but do not quantify the resulting cost implications. Furthermore, the relationship between these costs and commodity time window remains unexplored.
\end{enumerate}

To address these research gaps, we study the Scheduled Service Hub Network Design Problem (SS-H-NDP), in which a carrier determines which railway stations to upgrade as hubs and schedules capacitated truck and train services to transport commodities within their ready and due times. \rev{The problem is formulated} as a mixed-integer linear program (MILP) on a time-expanded network. To solve large-scale instances, we develop a  \rev{consolidation-based ALNS. A savings-based construction heuristic generates the initial solution, and an iterative destroy-and-repair process then improves routing and consolidation decisions.}
\rev{ALNS, first proposed by \citet{ropke2006adaptive}, has found widespread application in vehicle routing \citep{zamal2025two,bazelmans2025vehicle} as well as in SNDP \citep{liu2023service}.
The algorithm is based on a consolidation-preserving insertion heuristic, building on the solution representation of \citet{hewitt2023new}.} 
\rev{A group-path condition on commodity path structures, the group-path rule, ensures} that each insertion preserves the timing feasibility of existing consolidations.

This paper makes the following main contributions. 
\begin{enumerate}
\item We develop \rev{a consolidation-based ALNS} that integrates hub location, vehicle scheduling, and commodity routing decisions. At its core is a new labeling algorithm that avoids constructing a time-expanded network while maintaining feasible commodity consolidation and delivery schedules. This enables us to solve large-scale instances with up to 5,000 commodities and 480 time periods. 
\item We quantify the cost of separating hub location and vehicle scheduling decisions by comparing integrated and sequential planning under a consistent cost structure. We show that neglecting vehicle scheduling can lead to unnecessary hub investments and higher total costs, particularly when commodity time windows are tight. 
\item We examine how the commodity time window influences hub network design and consolidation decisions. Our results show that wider time windows generally allow the network to expand around existing hubs rather than requiring a substantially different network configuration.
\end{enumerate}


The remainder of the paper is organized as follows. Section~\ref{sec2} reviews the literature, and Section~\ref{sec:math} presents the problem and MILP formulation. \rev{Section \ref{sec:insertionHeur} describes the core of our algorithm, and Section~\ref{sec:hubOptimization} presents the consolidation-based ALNS.} Section~\ref{sec:experiment} presents computational experiments and managerial insights. Section~\ref{sec:conclusion} concludes the paper.

\section{Literature Review} \label{sec2}


This section reviews hub network design models that capture two key features of the SS-H-NDP. Sections~\ref{subsec:lit_service} and~\ref{subsec:lit_eos} cover service time and vehicle-based consolidation, respectively. Section~\ref{subsec:lit_temporal} reviews the few models that combine them by synchronizing commodities with vehicle departures, along with their solution methods. For comprehensive surveys, we refer to \citet{alumur2021perspectives} and \citet{basallo2021planning}.

\subsection{Service time in Hub Network Design} \label{subsec:lit_service}

Freight carriers compete by offering delivery time guarantees, such as next-day or same-day delivery. Hub location models represent these service time requirements (the end-to-end transportation time between an OD pair) in two ways. The first incorporates service time into the objective. For example, the latest arrival hub location problem minimizes the arrival time of the last commodity \citep{Kara2001}, but ignores transportation costs, which limits its applicability to cost-driven freight operations \citep{Campbell2009,Campbell2012}. The second minimizes transportation costs subject to service time constraints for each OD pair, a setting known as time-definite transportation. These constraints are expressed as limits on OD travel distances \citep{Campbell2009} or as a common time window for all OD pairs \citep{Alumur2009}. Some time-definite models also schedule commodities by deciding their release times at origins under a common delivery deadline \citep{Yaman2012,Karimi2018flow,Karimi2018biobjective}. In these models, later releases allow for more consolidation but leave less time for transportation.

These models explicitly address OD delivery times but simplify vehicle consolidation between hubs. Commodities leave each hub at a common time after the last inbound arrival, in vehicles without capacity limits \citep{Kara2001,Alumur2009,Yaman2012,Karimi2018biobjective,Karimi2018flow}. Hence, the models do not decide how many vehicles are required or which commodities share a vehicle and therefore cannot capture economies of scale that depend on vehicle load. Moreover, distance limits and common deadlines replace commodity-specific ready and due times, so the effect of commodity time window on hub network design remains unexplored.

\subsection{Vehicle-based consolidation in hub network design} \label{subsec:lit_eos}

Classical hub location models represent economies of scale by a constant discount on inter-hub arcs, so that a unit costs the same whether it travels in a full or a nearly empty vehicle \citep{alumur2021perspectives}. Instead, two streams of literature capture vehicle-based consolidation through vehicle costs: modular hub location models and integrated hub location with SNDP. First, modular hub location models install capacitated links at a fixed cost, producing stepwise transportation costs that depend on flow volume \citep{Yaman2005}. Subsequent studies apply such costs to access arcs and hub arcs \citep{Tanash2017}, consider multiple vehicle types in intermodal networks \citep{Serper2016}, and redesign Less-than-truckload networks under profit maximization \citep{li2025strategic}. \rev{\citet{Yildiz2021} extend this idea from links to multi-stop routes, choosing how many vehicles of each type serve each route under next-day time limits.} \rev{Stepwise costs make these models difficult, so several studies develop metaheuristics for large instances \citep{Corbern2016,Hoff2017,Miki2019,Wu2023}.} Second, models that integrate hub location with SNDP also select hubs together with fixed-cost or capacitated services \citep{sung2003integrated,yoon2008hub,uster2011benders,rothenbacher2016branch}. Some impose limits on route duration \citep{sung2003integrated,rothenbacher2016branch}, but none schedules vehicle departures.

These models represent vehicle consolidation using aggregated flows across the planning horizon. As a result, they assume that any two commodities on the same link can travel together, regardless of when each becomes available. With delivery deadlines, however, this assumption overestimates consolidation and thus the savings from operating hubs.

\subsection{Hub Network Design with scheduled vehicle dispatches} \label{subsec:lit_temporal}

We review studies addressing both service time and vehicle-based consolidation by synchronizing commodity flows with vehicle departures. \rev{Rather than incorporating the service time constraints as in Sections~\ref{subsec:lit_service}}, these models determine vehicle dispatches subject to capacity constraints. In contrast to vehicle-based models in Sections~\ref{subsec:lit_eos}, they allow commodities to share a vehicle only if they are available in the same hub at the same time. We exclude multi-period hub location models because hub decisions in our problem remain fixed throughout the planning horizon. These studies build on either hub location models or the scheduled service network design problem (SSNDP) .


The first approach extends hub location models with time periods. \citet{Masaeli2018} integrate commodity scheduling into a single-allocation hub location model, deciding hub locations, commodity holding, and vehicle dispatches in each period, and show that scheduling can change the optimal hub locations. Their model assumes that all demand is available in the first period and must be delivered by the end of the horizon. \citet{Shah2025} relax this assumption by introducing multi-period demand and delivery deadlines, and additionally consider hub inventory capacities. The second approach adds hub-related decisions to SSNDP, which schedules vehicle departures on a time-expanded network over a fixed hub network \citep{crainic2021service}. \citet{elbert2023combined} add hub location decisions and direct deliveries for intermodal rail transport, \citet{belieres2026scheduled} add terminal resource acquisition that constrains vehicle loading and unloading, and \citet{li2026demand} add hub location together with customer selection under uncertain commodity volumes. However, the model grows larger as the number of periods and commodities increases, limiting the use of finer time discretization to improve solution quality \citep{boland2019price}.

Both approaches rely on time-discretized formulations, solved directly by commercial solvers \citep{Masaeli2018,elbert2023combined} or by heuristics \citep{Shah2025,belieres2026scheduled,li2026demand}, and neither isolates the cost of ignoring synchronization in hub network design. In contrast, we develop a consolidation-based heuristic that bypasses the time-expanded network by tracking the feasible departure times of consolidated vehicles, which enables fine time discretizations in large instances. We then use this heuristic to compare integrated and sequential planning under the same vehicle-based cost structure across time window widths.

\section{Problem description and mathematical formulation}
\label{sec:math}
This section defines the problem statement and provides the corresponding MILP formulation. 

\subsection{Problem description}
\label{subsec:problemDescription}

The scheduled service hub network design problem (SS-H-NDP) integrates strategic hub location and tactical vehicle scheduling decisions for freight transportation. commodities can be transported directly by truck or through an intermodal network combining road and rail services. Transportation decisions depend on costs, delivery deadlines, and synchronizing vehicle services. \rev{A railway station can function as an intermodal hub only after it has been upgraded to support freight transfers between trucks and trains, including investment in loading and unloading equipment, temporary storage space, and staffing costs.} Both trucks and trains have limited capacities, while upgraded railway stations are assumed to have unlimited handling and storage capacity. 

Commodities may be held at their origins after their ready times, at destinations following early arrivals, or at upgraded stations. These stations serve as transshipment points between road and rail services or between train services, and as consolidation hubs where commodities can be combined on shared vehicles. Consolidation is particularly important for less-than-truckload transportation, where individual commodities do not fully utilize vehicle capacity. 

The objective is to minimize total transportation and station upgrade costs while determining which railway stations to operate as hubs. Transportation costs include fixed vehicle operating costs and variable costs based on commodity volumes, while station upgrade costs cover workforce, handling equipment, and loading facilities. The challenge lies in coordinating hub location, commodity routing, and vehicle scheduling while meeting delivery deadlines and enabling consolidation. The model therefore determines commodity routes, vehicle departure times, and the number of trucks and trains required.

\subsection{Arc-based formulation}
\label{subsec:mathFormulation}

\rev{The traditional time-expanded (arc-indexed) formulation follows the notation of \cite{crainic2021service}, with additions for hubs in our setting.} For notational brevity, assume that all services are direct services connecting two nodes. Let $\mathscr{G}^\text{PH} = (\mathscr{N}^\text{PH}, \mathscr{A}^\text{PH})$ represent the physical network, where $\mathscr{N}^\text{PH}$ is the set of railway stations ($\mathscr{H}^\text{PH}$) and the origin and destination of a set of commodities ($\mathscr{K}$). Each commodity $k \in \mathscr{K}$ has demand $q^k$, originates at $O(k)$ at ready time $o(k)$, and is destined for $D(k)$ with due time $d(k)$. Each hub $i \in \mathscr{H}^\text{PH} $ is uncapacitated. 


\rev{The problem is modeled} using a time-expanded network $\mathscr{G} = (\mathscr{N}, \mathscr{A})$, where nodes and arcs are time-dependent. The time horizon is divided into non-overlapping periods at all locations $i \in \mathscr{N}^\text{PH}$: $ \mathscr{T}_i = \{t_1^i, t_2^i,...,t^{i}_m\}$. For the remainder of the discussion, $(i,t_p^i) $ denotes node $i \in \mathscr{N}^\text{PH}$ at time $t_p^i \in \mathscr{T}_i$ and the node set $\mathscr{N}$ is defined as $ \mathscr{N} = \{(i,t_p^i)\mid i \in \mathscr{N}^\text{PH}, t_p^i \in \mathscr{T}_i \}$. 

\rev{Each arc is defined} in the form $a = ((i,t_p^i), (j,t_q^j) )$ as representing a service that departs from node $i$ at time $t_p^i$ to arrive at node $j$ at time $t_q^j$. Moreover, let $a_i$ and $a_j$ represent \rev{arc(s)} starting at node $i$ and the arc terminating at node $j$. The set of arcs $\mathscr{A}$ contains two types of arcs: holding arc ($\mathscr{A}_\mathscr{H}$) and transportation arc ($\mathscr{A}_\mathscr{T}$). The former takes the form $a = ((i,t_p^i), (i,t_{p+1}^{i}))$, modeling holding freight at node $i$, while the latter represents the transportation service in general. The cost of using service $a$ is $f_a$, and the unit freight-transportation cost for commodity $k \in \mathscr{K}$ is $c^k_a$. The hub upgrade cost is $c_i$. Each service arc, including road and railway, has capacity $u_a$. 

$x_a^k$ denotes the quantity of commodity $k$ transported on arc $a \in \mathscr{A}$, $y_a$ is a non-negative integer variable representing the number of vehicles (i.e., trucks or trains) operating on transportation arc $a$, and $z_i$ is a binary variable indicating whether railway station $i \in \mathscr{H}^{\text{PH}}$ is upgraded. The resulting MILP formulation is given below. 

\noindent
\begin{minipage}{\linewidth}
\begin{align}
     \min \quad \sum\limits_{a \in \mathscr{A}} f_{a} y_{a} + \sum\limits_{a\in \mathscr{A}} \sum\limits_{k \in \mathscr{K}} c_a^k x_a^k + \sum\limits_{ i \in \mathscr{H}^{\text{PH}}} c_iz_i\label{eq:objective}
\end{align}
\begin{align}
\textrm{s.t.} 
\quad \sum\limits_{a \in \mathscr{A}^+_{(i,t_p^i)}} x_{a}^k - \sum\limits_{a \in \mathscr{A}^-_{(i,t_p^i)}} x_{a}^k & = \begin{cases}
    q^k, & \text{if $(i,t) = (O(k), o(k))$},\\
    -q^k, & \text{if $(i,t) = (D(k),d(k))$},\\
    0, & \text{otherwise},\\
  \end{cases} & (i, t^i_p) \in \mathscr{N}, k \in \mathscr{K} \label{eq:flow_conservation}\\
\sum\limits_{k \in \mathscr{K}}x_a^k & \leq u_a y_{a} & a \in \mathscr{A}_\mathscr{T}
\label{eq:linking}\\
%
%
%
\sum\limits_{k \in \mathscr{K}}x_{a_i}^k & \leq M z_{i} & a_i \in \mathscr{A}_\mathscr{T}, i \in   \mathscr{H}^{\text{PH}} \label{eq:hub_access}\\ 
\sum\limits_{k \in \mathscr{K}}x_{a_j}^k & \leq M z_{j} & a_j \in \mathscr{A}_\mathscr{T}, j \in  \mathscr{H}^{\text{PH}}  \label{eq:hub_egress}\\
x_a^k & \geq 0 & a\in \mathscr{A}, k \in \mathscr{K} \label{eq:flow_var}  \\
y_{a} & \in \mathbf{Z_+}  & a \in \mathscr{A} \label{eq:service_var}  \\
z_{i} & \in \{0,1\}  & i \in \mathscr{H}^{\text{PH} },\label{eq:hub_var} 
\end{align}
\end{minipage}

\rev{where} for each  $(i,t) \in \mathscr{N}$,  we define $A^+_{(i,t_p^{i})} = \{ a = ((i^\prime,t_p^{i^\prime}), (j,t_q^j) ) \in \mathscr{A} \mid i^\prime = i, t_p^{i^\prime} = t_p^{i}\}$ and $A^-_{(i,t_p^{i})} = \{ a = ((j,t_q^j), (i^\prime,t_p^{i^\prime})  ) \in \mathscr{A} \mid i^\prime = i, t_p^{i^\prime} = t_p^{i}\}$.

The objective function \eqref{eq:objective} minimizes fixed vehicle operating costs, variable transportation costs, and station upgrade costs. Constraints \eqref{eq:flow_conservation} ensure flow conservation and demand satisfaction, while constraints \eqref{eq:linking} enforce vehicle capacity limits. Constraints \eqref{eq:hub_access} and \eqref{eq:hub_egress} restrict freight flows to upgraded hubs, with $M$ representing total demand since hub capacities are unrestricted. Finally, constraints \eqref{eq:flow_var}, \eqref{eq:service_var}, and \eqref{eq:hub_var} define the domains of the decision variables.

\section{A consolidation-preserving insertion heuristic}
\label{sec:insertionHeur}

\rev{In this section, we describe an insertion heuristic that optimizes the service network design \textit{given the hub configuration}. This heuristic inserts commodities one by one, while preserving existing consolidations through a tailored labeling algorithm. In Section~\ref{sec:hubOptimization}, we integrate this heuristic into an algorithm that optimizes the hubs themselves.}

\subsection{Consolidation-based solution representation}
\label{subsec:solution_rep}

\rev{The main challenge in inserting a commodity is tracking existing vehicle locations and departure times. Each insertion must keep existing consolidations feasible while exploiting slack time of onboard commodities’ time windows to adjust vehicle departures.} We adopt a consolidation-based approach and explicitly represent groups of commodities that share departure vehicles, as proposed by \cite{hewitt2023new}. This formulation lets us track, for each consolidation, both capacity usage and the associated departure time.
%
A solution consists of (i) a path \(P_k\) in the physical network for each commodity \(k\), connecting its origin \(O(k)\), at its ready time \(o(k)\), to its destination \(D(k)\) within its due time \(d(k)\), and (ii) a set of consolidations \(\Omega\). Each consolidation \(\omega \in \Omega\) is associated with an arc \(a_{\omega}\) and a subset of commodities \(K_{\omega}\), such that:
$\sum_{k \in K_{\omega}} q^k \leq Q_{\omega}$
%
where \(q^k\) denotes the quantity of the commodity \(k\) and $Q_{\omega}$ is the capacity of the consolidation vehicle. 

We distinguish between feasibility with respect to path and time resources. A solution is \textit{path-feasible} if, for every commodity \(k\) and for every arc \(a \in P_k\), a consolidation \(\omega \in \Omega\) exists such that \(k \in K_{\omega}\) and \(a = a_{\omega}\). Under path-feasibility, the path \(P_k\) of each commodity induces a sequence of consolidations:
$\Omega_k = (\omega_1,\dots,\omega_{\lvert P_k \rvert}),$
where \(\omega_i\) is the consolidation that transports commodity \(k\) on the \(i\)-th arc of \(P_k\).
For each consolidation \(\omega \in \Omega\), we define \(\delta^{-}(\omega)\) as the set of consolidations that must directly precede \(\omega\). Formally, \(\delta^{-}(\omega)\) contains all consolidations \(\omega'\) for which a commodity \(k \in K_{\omega}\) exists such that \(\omega'\) immediately precedes \(\omega\) in the sequence \(\Omega_k\). For notational convenience, we denote by \(\tau_{\omega} := \tau_{a_{\omega}}\) the travel time associated with consolidation \(\omega\).
A solution is \textit{time-feasible} if departure times \(\gamma_{\omega}\) exist for each consolidation \(\omega \in \Omega\) such that:
\begin{align}
    \gamma_{\omega} & \geq \gamma_{\omega^{\prime}} + \tau_{\omega^{\prime}} & \forall \omega \in \Omega, \forall \omega^{\prime} \in \delta ^-(\omega) & \tag {precedence} \\
    \gamma_{\omega} & \geq o(k) & \forall k \in K, \forall \omega = \text{first consolidation in $\Omega_k$}  & \tag{ready time}\\
    \gamma_{\omega} + \tau_{\omega}  & \leq d(k) & \forall k \in K, \forall \omega = \text{last consolidation in $\Omega_k$}  & \tag{due time.}
\end{align}

Every solution defines a directed \textit{precedence graph} $G_{\Omega}$, containing a node for every consolidation $\omega\in \Omega$ and an arc from $\omega'$ to $\omega$ whenever $\omega' \in \delta^{-}(\omega)$. \rev{Figure \ref{fig:two_commodity} illustrates the precedence graph for two commodities sharing a consolidation.} Given the precedence graph and the commodity paths, we can compute an interval $[\alpha_{\omega}, \beta_{\omega}]$ of feasible departure times for every consolidation $\omega$.  Symmetrically to $\delta^{-}(\omega)$, let $\delta^{+}(\omega)$ denote the set of consolidations that must immediately follow $\omega$. Processing the consolidations in a topological order of $G_{\Omega}$, a forward pass gives the earliest departure time
\begin{align}
\alpha_{\omega} = \max\Bigl\{
\max_{\omega' \in \delta^{-}(\omega)} \bigl(\alpha_{\omega'} + \tau_{\omega'}\bigr),\;
\max_{k \in K_{\omega} :\, \omega \text{ first in } \Omega_{k}} o(k)
\Bigr\},
\label{eq:forward_pass}
\end{align}
and a backward pass, in reverse topological order, the latest departure time
\begin{align}
\beta_{\omega} = \min\Bigl\{
\min_{\omega' \in \delta^{+}(\omega)} \beta_{\omega'},\;
\min_{k \in K_{\omega} :\, \omega \text{ last in } \Omega_{k}} d(k)
\Bigr\} - \tau_{\omega},
\label{eq:backward_pass}
\end{align}
with the conventions $\max \emptyset = -\infty$ and $\min \emptyset = +\infty$.

A solution is time-feasible if and only if $\alpha_{\omega} \leq \beta_{\omega}$ for every $\omega \in \Omega$. This interval calculation is analogous to determining the earliest and latest start/finish times in project scheduling \citep{malcolm1959application}. \rev{See Example~\ref{ex:interval} for the interval calculation on a small example. }

\rev{
\begin{example}

\begin{figure}[h!]
\centering
\begin{tikzpicture}[
    box/.style={draw, rectangle, minimum width=2cm, minimum height=1.1cm,
                align=center, font=\small, thick},
    solidbox/.style={box, draw=red!70!black},
    arrA/.style={-{Stealth[length=2.5mm]}, red, thick},
    arrB/.style={-{Stealth[length=3mm,width=2.5mm]}, line width=1.2pt,
                 dashed, black}
]
\node[solidbox]   at (0,0)    (n12) {$1 \to 2$\\$[0,30]$\\$\{A\}$};
\node[solidbox] at (4,0)    (n23) {$2 \to 3$\\$[20,40]$\\$\{A,B\}$};
\node[solidbox]   at (0,-2.0) (n02) {$0 \to 2$\\$[10,30]$\\$\{B\}$};
\draw[arrA] (n12.east) -- (n23.west);
\draw[arrA] (n02.east) -- (n23.west);
\end{tikzpicture}
\caption{Precedence graph of the consolidations for commodities $A$ (in solid) and $B$ (in dashed) sharing consolidation $2\to3$. The last line of each box lists the commodities it carries.}
\label{fig:two_commodity}
\end{figure}
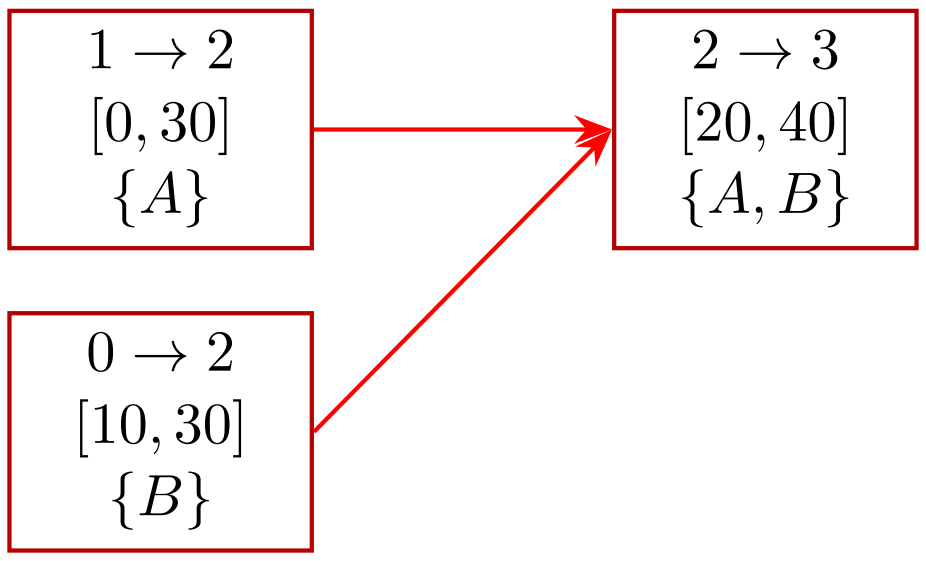
    
Commodity $A$, with time window $[0,60]$, is routed along $1\rightarrow2\rightarrow3$, and commodity $B$, with time window $[10,50]$, along $0\rightarrow2\rightarrow3$. Both share the consolidation on $2\rightarrow3$, and every arc has a travel time of 10. 

Figure \ref{fig:two_commodity} shows the precedence graph for these commodities. Each box represents a consolidation and lists its arc, feasible departure interval, and commodities. In the forward pass, $1\rightarrow2$ and $0\rightarrow2$ have no predecessors, so their earliest departure times equal the ready times $o(A)=0$ and $o(B)=10$. Consolidation $2\rightarrow3$ can depart only after both commodities have reached node 2, so $\alpha_{2\rightarrow3}=\max\{0+10,\,10+10\}=20$. In the backward pass, $2\rightarrow3$ is the last consolidation of both commodities, so it must arrive by $\min\{d(A),d(B)\}=50$, which gives $\beta_{2\rightarrow3}=50-10=40$. Its predecessors must then depart by $\beta_{1\rightarrow2}=\beta_{0\rightarrow2}=40-10=30$. All intervals are non-empty, so the solution is time-feasible. The example also shows how a shared consolidation couples the commodities.
\label{ex:interval}
\end{example}
}

\subsection{Consolidation-based labeling algorithm}
\label{subsec:consolidation_labeling}

\rev{The proposed heuristic constructs solutions} by inserting commodities sequentially at a minimum incremental cost while preserving existing consolidations. For each commodity $k$, the algorithm determines a route from $O(k)$ to $D(k)$ using existing or newly established consolidations, without changing the routes of previously inserted commodities. Joining an existing consolidation is inexpensive because its vehicles are already paid for, but it is feasible only if $k$ can depart within the consolidation's departure interval and sufficient vehicle capacity is available. Opening a new consolidation adds a fixed cost, but allows $k$ to depart immediately upon arrival. Each insertion is therefore formulated as a resource-constrained shortest path problem, where time is the resource, subject to the commodity time window $[o(k),d(k)]$ and feasible consolidation departure intervals, and minimizing incremental transportation costs. We solve this problem using the consolidation-based labeling algorithm described in the following.

\paragraph{Network}
The labeling algorithm routes commodity $k$ on the subnetwork of the physical network $\mathscr{G}^{\text{PH}}$ induced by $\{O(k),D(k)\}\cup\mathscr{H}^{+}$, where $\mathscr{H}^{+}\subseteq\mathscr{H}^{\text{PH}}$ is the set of open hubs. For an arc $a$ in this subnetwork, let $\Omega_a=\{\omega\in\Omega: a_\omega=a\}$ be the existing consolidations operating on $a$, with possibly different departure times. 

\paragraph{Resources}
We track time and cost. For a partial path from $O(k)$ to a node $i$, the resource vector $(t,c)$ gives its earliest arrival time at $i$ and its accumulated cost. It is $(o(k),0)$ at $O(k)$, and at every node $t$ must lie within the time window $[o(k),d(k)]$ of $k$. 

Based on the network and resources defined above, we first introduce a \rev{\enquote{naïve}} labeling algorithm to find the least-cost insertion for commodity $k$. Then, we show how this algorithm can actually break existing consolidations, and discuss how the labeling can be extended to guarantee preserving them.

\rev{Each partial path is encoded by a label $L=(i,t,c,\chi,L^{-})$, where $i$ is the node at which the path ends, $(t,c)$ is its resource vector, $\chi$ is the consolidation joined on the last arc, with $\chi=\text{null}$ if that arc opened a new consolidation, and $L^{-}$ is the predecessor label from which $L$ was extended.} The initial label $L_0=(O(k),o(k),0\rev{,\text{null},\text{null}})$ starts at the origin at the commodity ready time with zero cost.
Given a resource vector $(t,c)$ at node $i$, we extend the label along each outgoing arc, either by opening a new consolidation or by joining an existing one. Along an arc $a=(i,j)$, we update the vector using the travel time $\tau_a$, the fixed cost $f_a$, and the unit flow cost $c_a^k$. If $k$ opens a new consolidation on $a$, it departs immediately upon arrival, so $t'=t+\tau_a$ and $c'=c+f_a+c_a^k q^k$. If $k$ joins $\omega\in\Omega_a$, it must reach $i$ no later than $\omega$'s latest departure time (i.e., $t\le\beta_\omega$) and then waits, if needed, until $\omega$'s earliest departure time. Thus, $t'=\max\{t,\alpha_\omega\}+\tau_a$ and $c'=c+c_a^k q^k$, since the vehicles of $\omega$ are already paid for. 
\rev{In both cases, the new label has predecessor $L$, and $\chi'=\text{null}$ or $\chi'=\omega$, respectively.} We discard an extension if its time exceeds the commodity due time or if adding the commodity exceeds the vehicle capacity\rev{, and labels at $D(k)$ are not extended further. Labels are processed and pruned by the dominance rule (described later) when no label remains, we select the minimum-cost label at $D(k)$ and recover the path $P_k$ by following predecessor labels back to $L_0$}.

Although the naive labeling algorithm checks the departure time interval of each consolidation that the new commodity joins, it does not guarantee the time feasibility of the new solution, since the new path changes the precedence graph $G_{\Omega}$. In particular, $G_{\Omega}$ can become cyclic, in which case the forward and backward passes may result in empty departure time intervals. \rev{Example~\ref{ex:chain} illustrates two insertions that pass all checks of the labeling algorithm but still render existing consolidations infeasible.}

\begin{figure}[h!]
\centering
\tikzset{
    box/.style={draw, rectangle, minimum width=2cm, minimum height=1.1cm,
                align=center, font=\small, thick, fill=white},
    solidbox/.style={box, draw=red!70!black},
    dashedbox/.style={box, dashed, draw=black!70},
    incarrow/.style={-{Stealth[length=2.5mm]}, red, thick},
    newarrow/.style={-{Stealth[length=3mm,width=2.5mm]}, line width=1.2pt,
                     dashed, black},
    nodelabel/.style={font=\bfseries\small},
    violation/.style={font=\Large\bfseries, text=red!70!black},
    chainscale/.style={scale=1, transform shape}
}
\begin{subfigure}{\textwidth}
\centering
\begin{tikzpicture}[chainscale]
\node[solidbox] at (0,0)      (n12) {$1 \to 2$\\$[0,40]$\\$\{A\}$};
\node[solidbox] at (2.8,0)      (n24) {$2 \to 4$\\$[0,60]$\\$\{B\}$};
\node[solidbox] at (5.6,0)      (n45) {$4 \to 5$\\$[30,70]$\\$\{A,B\}$};
\node[solidbox] at (1.4,-2.2) (n23) {$2 \to 3$\\$[10,50]$\\$\{A\}$};
\node[solidbox] at (4.2,-2.2) (n34) {$3 \to 4$\\$[20,60]$\\$\{A\}$};
\draw[incarrow] (n12.south) -- (n23.north);
\draw[incarrow] (n23) -- (n34);
\draw[incarrow] (n34.north) -- (n45.south);
\draw[incarrow] (n24) -- (n45);
\end{tikzpicture}
\caption{Incumbent solution before inserting $C$}
\label{fig:chain_cons_init}
\end{subfigure}

\vspace{0.6em}

\begin{subfigure}[t]{0.49\textwidth}
\centering
\begin{tikzpicture}[chainscale]
\node[solidbox] at (0,0)      (n12) {$1 \to 2$\\\colorbox{black!18}{$[15,10]$}\\$\{A,C\}$};
\node[solidbox] at (2.8,0)      (n24) {$2 \to 4$\\$[25,30]$\\$\{B,C\}$};
\node[solidbox] at (5.6,0)      (n45) {$4 \to 5$\\\colorbox{black!18}{$[45,40]$}\\$\{A,B,C\}$};
\node[solidbox] at (1.4,-2.2) (n23) {$2 \to 3$\\\colorbox{black!18}{$[25,20]$}\\$\{A\}$};
\node[solidbox] at (4.2,-2.2) (n34) {$3 \to 4$\\\colorbox{black!18}{$[35,30]$}\\$\{A\}$};
\foreach \x/\t in {0/15,2.8/25,5.6/35} \node[nodelabel] at (\x,1.3) {\t};
\draw[newarrow] (n12) --  (n24);
\draw[newarrow] (n24) -- (n45);
\draw[incarrow] (n12.south) -- (n23.north);
\draw[incarrow] (n23) -- (n34);
\draw[incarrow] (n34.north) -- (n45.south);
\draw[incarrow] ([yshift=-6pt]n24.east) -- ([yshift=-6pt]n45.west);
\path (2.8,3.9); 
\end{tikzpicture}
\caption{Solution inserting $C$ joins $1\to2$ and then $2\to4$}
\label{fig:chain_cons_after}
\end{subfigure}
\hfill
\begin{subfigure}[t]{0.49\textwidth}
\centering
\begin{tikzpicture}[chainscale]
\node[solidbox]  at (0,0)      (n12) {$1 \to 2$\\\colorbox{black!18}{$[15,10]$}\\$\{A,C\}$};
\node[solidbox]  at (2.8,0)      (n24) {$2 \to 4$\\$[0,30]$\\$\{B\}$};
\node[dashedbox] at (2.8,2.4)    (n24n){$2 \to 4$\\$[25,30]$\\$\{C\}$};
\node[solidbox]  at (5.6,0)      (n45) {$4 \to 5$\\\colorbox{black!18}{$[45,40]$}\\$\{A,B,C\}$};
\node[solidbox]  at (1.4,-2.2) (n23) {$2 \to 3$\\\colorbox{black!18}{$[25,20]$}\\$\{A\}$};
\node[solidbox]  at (4.2,-2.2) (n34) {$3 \to 4$\\\colorbox{black!18}{$[35,30]$}\\$\{A\}$};
\foreach \x/\t in {0/15,5.6/35} \node[nodelabel] at (\x,1.3) {\t};
\node[nodelabel] at (2.8,3.6) {25};
\draw[newarrow] (n12.north east) -- (n24n.west);
\draw[newarrow] (n24n.east) -- (n45.north west);
\draw[incarrow] (n12.south) -- (n23.north);
\draw[incarrow] (n23) -- (n34);
\draw[incarrow] (n34.north) -- (n45.south);
\draw[incarrow] (n24) -- (n45);
\path (2.8,3.9); 
\end{tikzpicture}
\caption{Solution inserting $C$ joins $1\to2$, opens its own $2\to4$.}
\label{fig:chain_cons_leave}
\end{subfigure}
\caption{Precedence graph of the consolidations in Example~\ref{ex:chain}.}
\label{fig:chain_cons}
\end{figure}
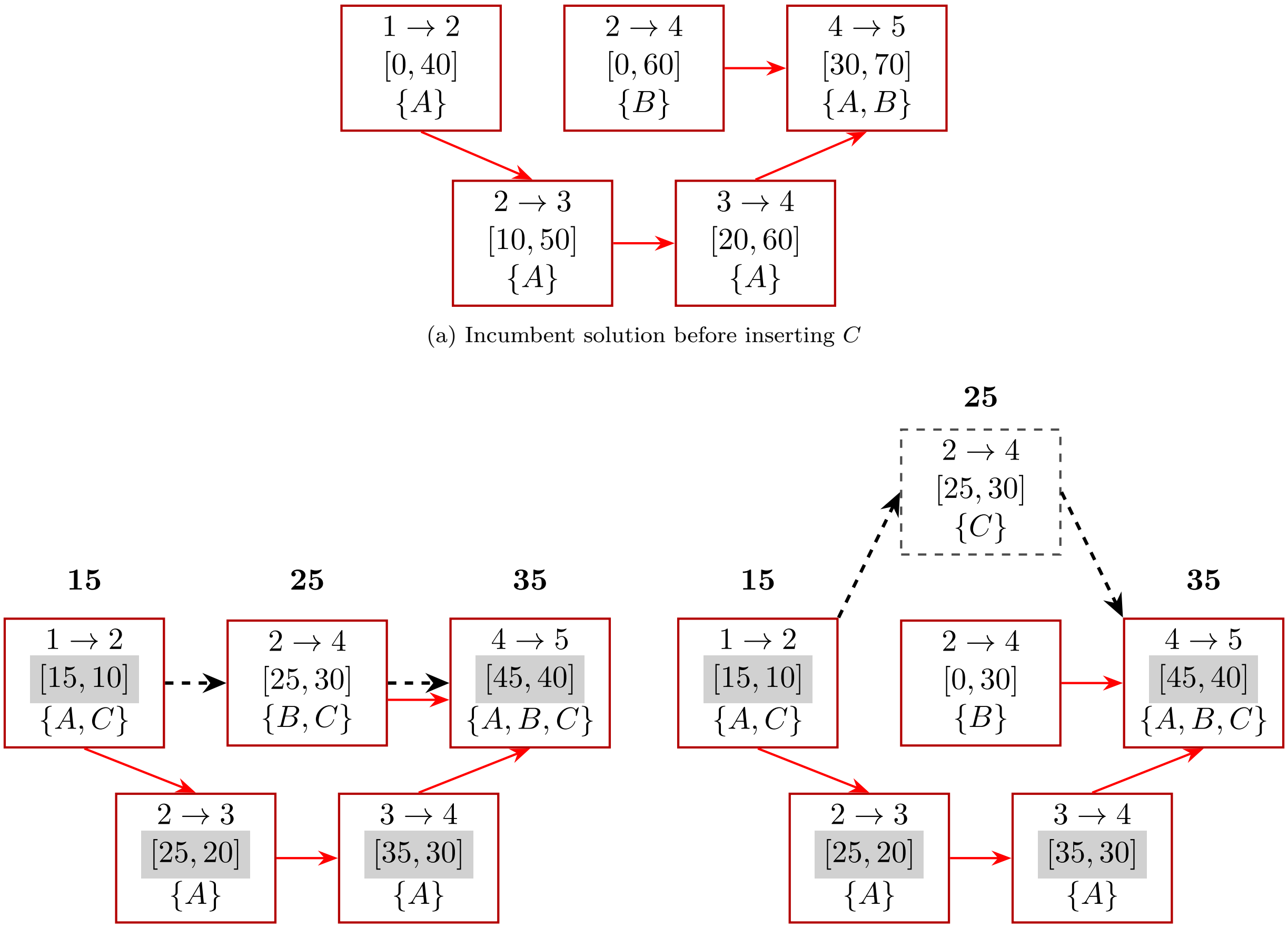

\begin{example} [\rev{Breaking consolidations}]
Consider a network \rev{with a travel time of 10 on every arc}, where commodity $A$, with time window $[0,80]$, is routed along $1\rightarrow2\rightarrow3\rightarrow4\rightarrow5$, 
and commodity $B$, with time window $[0,100]$, along $2\rightarrow4\rightarrow5$. A third commodity $C$, with time window $[15,50]$ and origin--destination pair $(1,5)$, must be inserted. 

Figure~\ref{fig:chain_cons} illustrates the precedence graph of the consolidations before and after inserting commodity $C$. All conventions follow in Figure~\ref{fig:two_commodity}.

In the first case (Figure~\ref{fig:chain_cons}b), the new commodity C is routed over the path $1\rightarrow 2 \rightarrow 4 \rightarrow 5$ and re-uses existing consolidations on all legs. In the second case (Figure~\ref{fig:chain_cons}c), the commodity uses the same physical path, but uses a new consolidation on leg $2\rightarrow 4$. In both cases, the departure time intervals are infeasible for the legs highlighted in grey because the departure time at $t=15$ for the leg $1\rightarrow 2$ propagates over the lower path of the precedence graph, but this is ignored by the naive labeling algorithm.
\label{ex:chain}
\end{example}


\rev{As illustrated, the naive labeling can result in infeasibilities when the inserted commodity creates parallel directed paths between consolidations in the precedence graph. To exclude these situations, we extend the algorithm with the following constraint.}

\paragraph{Group-path constraint}

\rev{This rule forbids an insertion from creating a second path between two consolidations in the precedence graph. To define it, we introduce the concept of a\textit{group}, which is a connected component of the precedence graph. Within each group, the consolidations that $k$ joins must form one unbroken sequence in $\Omega_k$, and each step of this sequence must follow an existing arc of $G_\Omega$. Formally, if $k$ joins consolidation $\omega$ directly after consolidation $\chi$ of the same group, then $\omega\in\delta^{+}(\chi)$. Thus, $k$ enters each group at most once and moves inside it only along incumbent consolidations. Because a commodity enters each group at most once and moves within it only along existing precedence arcs, an insertion never creates a second path between two consolidations. Consequently, the new commodity's timing propagates along a single chain of consolidations, all of which the labeling algorithm has already checked against their departure intervals, so it cannot shift the departure intervals of existing consolidations into conflict with one another. The two insertions in Example~\ref{ex:chain} violate the rule in its two possible ways: a jump between two unconnected consolidations, and leaving the group and returning to it. }

Based on the network, resources, and path-structural \rev{constraint}, we now present our consolidation-based labeling algorithm, including the label definition, extension rules, dominance algorithm, and label processing. Each partial path is encoded by a label $L=(i,t,c,\mathcal{V},\chi,L^{-})$, where $i$ is the node at which the path ends, $(t,c)$ is its time--cost resource vector, \rev{$\mathcal{V}$ denotes the set of groups the path has joined}, $\chi$ is the consolidation joined on the last arc, with $\chi=\text{null}$ if that arc opened a new consolidation, and $L^{-}$ is the predecessor label from which $L$ was extended. 
Following predecessor labels back to the initial label $L_0 = (O(k),o(k),0,\emptyset,\text{null},\text{null})$ recovers the full path. 
Let $g(\omega)$ denote the consolidation group $\omega$ in the incumbent solution, which remains fixed during labeling.

For any label at a node $i\neq D(k)$, we attempt to extend it along every arc $a=(i,j)$ of the subnetwork in two ways. First, we always attempt to open a new consolidation on $a$. The new label has $\chi'=\text{null}$ and \rev{$\mathcal{V}'=\mathcal{V}$}. Second, for each incumbent consolidation $\omega\in\Omega_a$, 
we attempt to join $\omega$ if it satisfies all \rev{three} conditions: (i) $\omega$ has sufficient residual capacity; (ii) $t\le\beta_\omega$; and \rev{(iii) $g(\omega)\notin\mathcal{V}$, or $\chi\neq\text{null}$ and $\omega\in\delta^{+}(\chi)$ (group-path rule). The first part lets $k$ enter a group it has not joined before, while the second lets it continue within its current group along an incumbent arc.} In the latter case, the new label has $\chi'=\omega$ and \rev{$\mathcal{V}'=\mathcal{V}\cup\{g(\omega)\}$}.
In both cases, we discard the extension if $t'>d(k)$, and labels at $D(k)$ are not extended further.

A label $L_1$ dominates a label $L_2$ at the same node if $t_1\le t_2$ and $c_1\le c_2$, with at least one inequality strict. When a label is created, discard it if an existing label at its node dominates it; otherwise, keep it and remove any labels it dominates. Because the dominance rule ignores \rev{$\mathcal{V}$} and $\chi$, it is heuristic, as the discarded label may have extensions that the dominating label cannot. 
We store unprocessed labels in a priority queue ordered by $t$, and extend the label with the smallest arrival time first. When the queue is empty, we select the minimum-cost label at $D(k)$ and recover $ k$'s path by backtracking. If no label reaches $D(k)$, we do not insert $ k$. \ref{app:pseudocode} provides the pseudocode for our consolidation-based labeling algorithm.
After insertion, we recompute the departure time intervals for the groups that are touched by the new path.

\section{Optimizing the hub configuration}
\label{sec:hubOptimization}
\rev{We integrate the insertion heuristic into a consolidation-based ALNS aimed at solving realistic-sized instances. The ALNS uses the same consolidation-based representation discussed in the previous section, and repeatedly uses the insertion heuristic to (re-)route commodities.
The initial solution is obtained through a savings-based approach: all stations are initially open, and we iteratively close a station only if re-routing its commodities improves the objective value.  Because each candidate closure is evaluated on the resulting re-routed and re-consolidated solution, these station decisions capture hub-configuration and service-scheduling effects simultaneously. 
We further refine the routing and consolidation decisions by iteratively destroying and repairing the solution.}

\rev{\subsection{Savings-based constructive heuristic}}
\label{subsec:saving_heu}

The construction heuristic begins by upgrading all candidate stations, then iteratively closes one station at a time whenever doing so reduces total cost. Closing facilities based on realized savings is well established; for example, \citet{de2017solving} start with all facilities open and close them according to assignment-cost savings, producing high-quality solutions for the uncapacitated facility location problem. 
In the SS-H-NDP, however, the saving from closing a station is not determined by assignment or routing costs alone. It also depends on whether displaced commodities can be consolidated at other stations, when the resulting vehicles depart, and whether all commodities still meet their due times. {\color{blue}We therefore evaluate each closure by its saving: the change in objective value after re-routing the displaced commodities using the consolidation-based labeling algorithm of Section~\ref{subsec:consolidation_labeling}. Each re-routing updates the consolidations, vehicle counts, and departure-time intervals, so the saving already reflects the vehicle-scheduling decisions induced by the closure. Thus, the station selection step mimics integrated planning by evaluating a hub decision together with the scheduled services it enables and the timing effects on consolidation.}

Formally, the procedure has four steps. First, we open all stations and construct an initial routing by inserting the commodities one at a time, in ascending order of relative slack. The relative slack for each commodity is the difference between the due and ready times and the shortest path time between origin and destination. Stations with no flow are closed immediately. Second, we rank the upgraded stations by their estimated saving from closing. For an upgraded station $j$, let $K_j$ denote the set of commodities whose path uses $j$. The estimated saving for station $j$ is
\begin{align}
\hat{\Delta}_j = c_j - \sum_{k\in K_j}\bigl(C_k^{\text{dir}} - C_k\bigr)
\label{eq:saving_estimate}
\end{align}
where $C_k^{\text{dir}}$ is the cost of shipping $k$ on its direct road arc, and $C_k$ is the current cost of $ k$'s path, with the fixed cost of each consolidation shared equally among its commodities. Third, we evaluate the stations in decreasing order of $\hat{\Delta}_j$ and compute the actual saving $\Delta_j = Z - Z_j$, where $Z$ and $Z_j$ are the objective values before and after closing $j$. Closing $j$ removes the commodities in $K_j$. The labeling algorithm re-routes those commodities while keeping all other paths fixed, and closes any other station left without flow. If the actual saving is positive, we close the station, set the re-routed solution as the incumbent, and return to step 2. Otherwise, we compute the actual saving of the next station in the decreasing order of $\hat{\Delta}_j$. The procedure terminates when no upgraded station yields a positive saving. The pseudocode for this step is in \ref{app:alg_savings}.

\subsection{Destroy and repair}
\label{subsec:ALNS}


\rev{We improve the routing and consolidation decisions of the construction solution using ALNS.} 
No new stations are upgraded during this procedure, but stations with no remaining flow are closed. 
We implement the algorithm using the Python ALNS framework developed by \citet{Wouda2023}. At each iteration, a destroy operator removes $q$ commodities, where $q$ is sampled from predefined ranges based on the instance size. We consider two destroy operators: \emph{random removal}, which selects commodities uniformly, and \emph{worst-cost removal}, which selects those with the highest routing costs, including truck and rail costs, with fixed costs shared equally among commodities in the same consolidation. Removing a commodity updates the remaining vehicle assignments and eliminates empty consolidations. The removed commodities are then reinserted sequentially using the consolidation-based labeling algorithm. 

We consider two repair operators that differ in insertion order: random or ascending relative slack. Operator selection follows an adaptive roulette-wheel mechanism, while simulated annealing determines solution acceptance. The search terminates when the maximum number of iterations or the time limit is reached, and the algorithm returns the best solution found. Finally, the algorithm returns the direct transportation solution, in which all commodities are transported by truck without using upgraded hubs, if it yields a lower total cost.

\section{Computational experiments} \label{sec:experiment}
This section describes the instance generation procedure, examines the value of consolidation, evaluates the proposed savings-based ALNS algorithm against a commercial solver, and quantifies the benefits of the SS-H-NDP over sequential planning.

\subsection{Experimental design} \label{subsec:exp_design}
We use an open-source SNDP instance generator from \cite{bonnet2025complex} with minor adaptations to our problem settings. The generator produces instances of the SNDP with hub-and-spoke topologies mimicking the structural characteristics of real-world freight transportation networks. All instances can be found at \cite{tundulyasaree2026instances}. 

The network comprises railway stations (hubs) and demand nodes located at exponentially distributed distances from the stations. Small and large instances span 500 x 500 km with 10 stations and 1,000 x 1,000 km with 20 stations, respectively. Each station connects to approximately four demand nodes on average, forming a hub-and-spoke network.

We extend the generator's single-mode network by adding a railway network. The road network connects demand nodes to stations and one to another. The physical railway network is a planar graph containing $70\%$ of the arcs of a maximal planar graph, mimicking a real railway system where not every station is directly connected. Based on this physical network, we construct a service network graph that includes a direct connection between any pair of stations reachable in the physical graph; we use this service network for computation. The service network, with direct station-to-station connections, ensures that stations are not upgraded solely to reach other stations, and we also allow each demand to use either direct transportation or travel via a station.

A train has a homogeneous transport capacity of 400 units, whereas each truck has a capacity of 40 units. The variable transportation cost for a truck is five monetary units per km per demand unit, and the fixed cost is zero. For rail transport, the cost structure consists of a fixed cost of nine monetary units per kilometer, plus a variable (flow-dependent) cost of three monetary units per km per demand unit. At these fixed-to-variable cost ratios, consolidation makes sense compared to using only elementary shortest paths, while variable costs still contribute a larger share of the final costs, in line with what we experience in practice. 

Commodities originate at any demand node and end at another demand node belonging to another station. Fitting to a less-than-truckload setting, each commodity's demand is drawn from $N(8, 0.8)$, compared to a truck capacity of 40. All commodities must feasibly reach their destination within the time windows. To translate the distance-based network into travel times on the planning horizon, we normalize arc travel times relative to the total time period $T$, assuming that the longest arc in the network accounts for $20\%$ of $T$. To ensure that each commodity can be scheduled within the planning horizon $T$, we randomly set commodity $k$'s ready time $o\left(k\right) \in [0, T - L\left(k\right) - f\left(k\right)]$, i.e., the earliest possible pickup time, so that the corresponding delivery time remains within operating hours, in line with \cite{boland2017continuous}. There, $L\left(k\right)$ is the shortest travel time from origin $O\left(k\right)$ to destination $D\left(k\right)$. $f\left(k\right)$ is the additive time-window flexibility, randomly drawn from $N\left(nL, nL/6\right)$, where $L$ is the average over all $L\left(k\right)$ and $n \in \{0.25, 0.5, 0.75\}$.

\rev{Since the generator does not provide hub costs, we compute a uniform upgrade cost following \cite{ebery2000capacitated}, adopted in the hub location benchmarking instances. \cite{ebery2000capacitated} set the hub fixed cost to the total flow cost difference between a network with a single central hub and one in which all nodes are hubs, divided by  the number of hubs in the optimal solution. Similarly, our upgrade cost is set by multiplying a scaling factor $\lambda \in \{1, 1.25, 1.5\}$ by the difference between the objective value with all stations upgraded at no cost and the objective value when no stations are upgraded, and then dividing by the total number of available stations. Both objectives are computed at the minimum time-window flexibility ($\text{TW}=0.25$), and the resulting cost is used for all time-window levels.

For $\lambda=1$, the upgrade cost per station (in thousands of monetary units) is $\{11.7,\allowbreak 27.0,\allowbreak 47.2,\allowbreak 64.2,\allowbreak 90.9\}$ for the small instances (100--500 commodities) and $\{145.1,\allowbreak 341.8,\allowbreak 545.7,\allowbreak 785.0,\allowbreak 987.2\}$ for the large instances (1{,}000--5{,}000 commodities). $\lambda$ matches the hub-cost tuning role in \citet{ebery2000capacitated}. We calibrate costs at $\text{TW}=0.25$, i.e., the tightest schedules. Since larger time windows increase consolidation savings, upgrade cost become relatively cheaper. We also scale costs with flows and distances to keep the upgrade and transportation cost trade-off comparable across instances. With mean demand 8 and trucking cost 5 per unit-km, one upgrade is equivalent to transporting all demand an extra road 2.9-4.5\,km (small) or 3.6-4.9\,km (large).}

In the following sections, $\texttt{\#comm}\_\texttt{TW}\_\texttt{Cost}$ denotes instance names, where $\#\text{comm}$ indicates the number of commodities, $\text{TW}$ is the level of time window flexibility, and $\text{Cost}$ corresponds to the hub cost multiplier unit. Table \ref{tab:instance_set} summarizes the characteristics of the instance set.

\begin{table}[H]
\centering
\caption{Instance set characteristics}
\label{tab:instance_set}
\begin{tabular}{@{}llccc@{}}
\toprule
Instance set & \#commodities & \multicolumn{1}{l}{area size (sq.km)} & \multicolumn{1}{l}{\#stations} & \multicolumn{1}{l}{T} \\ \midrule
Small & 100, 200, 300, 400, 500 & 500 x 500 & 10 & 240 \\
Large & 1000, 2000, 3000, 4000, 5000 & 1000 x 1000 & 20 & 480 \\ \bottomrule
\end{tabular}
\end{table}
%

\subsection{Benchmarking tests on SSNDP instances}
\label{subsec:bench_ssnd}

Our problem involves selecting hubs to upgrade and routing commodities through the resulting network, including scheduling line departures. To evaluate our methodology, we first benchmark the consolidation-based labeling algorithm and the ALNS improvement scheme for the SSNDP.

\begin{table}[H]
\centering
\caption{Aggregated results for SSND instances}
\label{tab:bench-ssnd}
\resizebox{\textwidth}{!}{%
\begin{tabular}{@{}llrrlrrrrlrrr@{}}
\toprule
 & & \multicolumn{2}{c}{Construction} & & \multicolumn{4}{c}{ALNS} & & \multicolumn{3}{c}{Gurobi} \\ \cmidrule(lr){3-4} \cmidrule(lr){6-9} \cmidrule(l){11-13}
\multicolumn{1}{c}{Set} & \multicolumn{1}{c}{TW} & \multicolumn{1}{c}{\%} & \multicolumn{1}{c}{time(s)} & & \multicolumn{1}{c}{\%} & \multicolumn{1}{c}{LB gap (\%)} & \multicolumn{1}{c}{\#BKS} & \multicolumn{1}{c}{time(s)} & & \multicolumn{1}{c}{\%} & \multicolumn{1}{c}{MIPGAP (\%)} & \multicolumn{1}{c}{time(s)} \\ \midrule
\multirow{3}{*}{Small} & 0.25 & 0.89 & 0.3 &  & 0.11 & 0.12 & 0/5 & 808.4 &  & 0.00 & 0.01 & 2328.0 \\
 & 0.5 & 2.01 & 0.3 &  & 0.10 & 2.29 & 1/5 & 994.6 &  & 0.06 & 2.25 & 8804.6 \\
 & 0.75 & 2.30 & 0.4 &  & 0.05 & 7.77 & 4/5 & 1328.2 &  & 0.58 & 8.26 & 10800.0 \\
\midrule
\multirow{3}{*}{Large} & 0.25 & 1.59 & 40.0 &  & 0.24 & 3.26 & 1/5 & 3848.2 &  & 0.04 & 3.07 & 21600.0 \\
 & 0.5 & 1.30 & 74.4 &  & 0.08 & 8.06 & 5/5 & 6853.6 &  & 2.13 & 9.90 & 21600.0 \\
 & 0.75 & 0.99 & 82.6 &  & 0.11 & 7.32 & 5/5 & 5682.2 &  & 6.78 & 13.10 & 21600.0 \\
\bottomrule
\end{tabular}%
}
\par\vspace{2pt}
\end{table}



%

We evaluate only the ALNS algorithm component on SSNDP, assuming that all candidate stations in the network are upgraded. Table \ref{tab:bench-ssnd} compares the construction heuristic and ALNS with Gurobi, aggregated by instance set and time-window width (TW). Each row averages the five instances of a set and TW, one per number of commodities, with detailed per-instance results in \ref{app:bench_ssnd}. \rev{Because Gurobi cannot find optimal solutions for most instances, we evaluate solution quality relative to the best-known solution (BKS). For each instance, we define the BKS as the better (i.e., lower) objective value between (i) the best objective found across five ALNS runs and (ii) Gurobi incumbent solution.} The \% columns report the relative gap of the construction solution to the BKS, the mean objective over the five ALNS runs, and the Gurobi incumbent, respectively. \rev{For Gurobi solution, MIPGAP is the relative gap between the incumbent objective value and the best objective bound.} To assess ALNS against a bound, the LB gap is $(z_{\text{ALNS}}-LB)/z_{\text{ALNS}}$, where $z_{\text{ALNS}}$ is the mean ALNS objective and $LB=z_{\text{Gurobi}}(1-\text{MIPGAP})$ is the best lower bound reported by Gurobi. LB gap is therefore directly comparable to the MIPGAP. The column \#BKS counts the instances in which the mean ALNS objective is strictly lower than the Gurobi incumbent. All time columns report mean computation times in seconds, and Gurobi runs with a time limit of 3 hours (10,800 seconds) for small instances and 6 hours (21,600 seconds) for large instances.



In small instances, the construction heuristic and ALNS come close to Gurobi. The construction heuristic requires at most about one second and is on average 1.73\% above the BKS (0.89--2.30\% across TW). However, given 106--3,303 seconds, ALNS narrows this gap to at most 0.11\% at each TW, comparable to Gurobi incumbents (0.00--0.58\%). ALNS outperforms Gurobi in 5 of 15 cases, four of which occur at $\mathrm{TW}=0.75$, where Gurobi reaches the time limit. The LB gap of ALNS closely follows Gurobi's MIPGAP at every TW.

In large instances, the construction heuristic finds good solutions quickly. In 40--83 seconds on average, it is within 1.29\% of the BKS, and for $\mathrm{TW}\geq0.5$ it is on average closer to the BKS than the Gurobi incumbents obtained after six hours. With further improvement, ALNS outperforms Gurobi in 11 of 15 instances, including all ten instances with $\mathrm{TW}\geq0.5$, and stays within 0.14\% of the BKS on average, while requiring 3,848--6,854 seconds on average compared to Gurobi's 21,600-second limit. Its solutions are also of good quality with respect to the lower bound, with an average LB gap of 6.2\%, comparable to Gurobi's MIPGAP at $\mathrm{TW}=0.25$ and smaller for wider time windows.



\subsection{Benchmarking tests on SS-H-NDP instances}
\label{subsec:bench_ssnd_h}

After evaluating the consolidation-based heuristic, we integrate the station upgrade decision. 
%
We evaluate the \rev{consolidation-based ALNS} on the full model. Table~\ref{tab:bench-hub} follows the format of Table~\ref{tab:bench-ssnd}, with the  as the construction heuristic in Section~\ref{subsec:saving_heu}. \ref{app:bench_ssnd} reports the results at the instance level. Gurobi did not find a \rev{feasible} solution for four of large instances with $\mathrm{TW}=0.5$ and seven of with $\mathrm{TW}=0.75$ within the 6-hour limit. The \#BKS entry is marked with an asterisk because the Gurobi columns, LB gap, and \#BKS values are computed over the remaining instances.

\begin{table}[H]
\centering
\caption{Aggregated results for SS-H-NDP instances}
\label{tab:bench-hub}
\resizebox{\textwidth}{!}{%
\begin{tabular}{@{}llrrlrrrrlrrr@{}}
\toprule
 & & \multicolumn{2}{c}{Construction} & & \multicolumn{4}{c}{ALNS} & & \multicolumn{3}{c}{Gurobi} \\ \cmidrule(lr){3-4} \cmidrule(lr){6-9} \cmidrule(l){11-13}
\multicolumn{1}{c}{Set} & \multicolumn{1}{c}{TW} & \multicolumn{1}{c}{\%} & \multicolumn{1}{c}{time(s)} & & \multicolumn{1}{c}{\%} & \multicolumn{1}{c}{LB gap (\%)} & \multicolumn{1}{c}{\#BKS} & \multicolumn{1}{c}{time(s)} & & \multicolumn{1}{c}{\%} & \multicolumn{1}{c}{MIPGAP (\%)} & \multicolumn{1}{c}{time(s)} \\ \midrule
\multirow{3}{*}{Small} & 0.25 & 0.67 & 1.0 &  & 0.08 & 0.09 & 0/15 & 636.3 &  & 0.00 & 0.01 & 2731.3 \\
 & 0.5 & 1.06 & 1.2 &  & 0.13 & 4.68 & 6/15 & 925.6 &  & 1.10 & 5.51 & 10800.0 \\
 & 0.75 & 1.39 & 1.5 &  & 0.14 & 11.73 & 11/15 & 1068.5 &  & 2.65 & 13.74 & 10800.0 \\
\midrule
\multirow{3}{*}{Large} & 0.25 & 0.78 & 124.7 &  & 0.03 & 11.37 & 10/10 & 2120.1 &  & 4.22 & 14.88 & 21600.0 \\
 & 0.5 & 0.75 & 277.1 &  & 0.05 & 17.40 & 6/6$^{*}$ & 4914.5 &  & 22.13 & 29.63 & 21600.0 \\
 & 0.75 & 0.61 & 352.6 &  & 0.07 & 18.75 & 3/3$^{*}$ & 6662.1 &  & 24.34 & 31.31 & 21600.0 \\
\bottomrule
\end{tabular}%
}
\par\vspace{2pt}
\end{table}


For small instances, the construction heuristic already produces good solutions in about one second (1.0--1.5~s on average), with an average gap of 1.04\% to the BKS. At $\mathrm{TW}=0.25$, where Gurobi is essentially optimal (average MIPGAP of 0.01\%), construction solutions are on average 0.67\% above BKS. For wider time windows, they are at most 1.39\% above the BKS on average. This performance is largely driven by correct upgrade decisions: for the 24 instances that Gurobi solves to near optimality (gap below 0.7\%), the heuristic matches the exact upgrade set in 14 cases and differs by only one upgraded station in 7 cases (see \ref{app:station_table}). ALNS then reduces the average gap to the BKS from 1.04\% to 0.12\%, using 636--1,069 seconds on average. Its advantage over Gurobi grows with the time window: at $\mathrm{TW}=0.25$, Gurobi provides the BKS for all 15 instances, while the mean ALNS objective is lower than the Gurobi incumbent in 6 and 11 of 15 instances at $\mathrm{TW}=0.5$ and $0.75$, respectively. Similarly, the LB gap of ALNS is below 0.1\% at $\mathrm{TW}=0.25$ and remains smaller than Gurobi's MIPGAP for wider time windows (4.68\% and 11.73\% versus 5.51\% and 13.74\%).

No large instance is solved to optimality within the 6-hour limit, and Gurobi does not find a feasible solution for 11 of the 30 instances, all with $\mathrm{TW}\geq0.5$. \rev{We exclude those cases when determining BKS from the aggregated table.} Even when it does, its incumbents are far from the BKS, with its average gap above the BKS ranging from 4.22\% to 24.34\%.
The savings-based construction heuristic alone comes within 0.61--0.78\% of the BKS on average in 124.7--352.6~seconds, and is thus considerably closer to the BKS than Gurobi at every time window width. ALNS further reduces this gap to at most 0.07\% and outperforms the Gurobi incumbent on every instance for which Gurobi finds a feasible solution, using 2,120--6,662~seconds on average, well below Gurobi's limit of 21,600~s. Because Gurobi's incumbents are weak, we also assess ALNS against Gurobi's lower bound: the LB gap of ALNS increases with $\mathrm{TW}$ from 11.37\% to 18.75\%, yet remains smaller than Gurobi's own MIPGAP at every $\mathrm{TW}$.

\subsection{The cost of ignoring time in hub network design}
\label{subsec:managerial}


Typically, hub networks are defined first at the strategic level, and then transport services are designed based on this predetermined infrastructure \citep{STEADIESEIFI20141,schiewe2022integrated, CRAINIC2025100157}. Using such a sequential approach, time dimensions, such as commodity ready and due times and vehicle scheduled departure times, are not considered during the strategic planning phase. As a result, the hub-decision phase overestimates the consolidation potential and underestimates the total cost. In this section, the cost of ignoring time in hub network design is measured by the price of sequentiality (PoS), the relative objective difference between sequential and integrated planning \citep{schiewe2022integrated}. Moreover, we describe the mechanisms driving this difference and show how they vary with commodity time window.

For the sequential approach, we first locate the hubs by solving the MILP as in Section \ref{subsec:mathFormulation}, but instead on the physical network. The flat model (in \ref{app:flat_model}) is identical to the full model except that it omits the scheduling component: we ignore commodity ready and due times, and we do not decide on scheduled service departures. In addition, the cost structure, demand-satisfaction constraints, objective, and decisions are unchanged. This procedure is well established and consistent with several studies \citep{yoon2008hub, rothenbacher2016branch, setiawan2025role, li2025strategic}. We then use the station upgrade decisions to define the network on which we design the services, including the schedule of service departure times. To enable a fair comparison with the integrated approach, we first solve the model to optimality and then apply our heuristic for scheduled service network design to the resulting subproblem. In this last step, we solve the problem assuming all predetermined hub locations are already open. For the integrated approach, we use our consolidation-based ALNS. For comparability, we run the destroy-and-repair refinement five times under each planning approach and report the mean objective.

In what follows, the considered instances are 18 small (300/500 commodities) and 12 large (3,000/5,000 commodities), all with time-window flexibility $\in\{0.25,0.5,0.75\}$; hub cost factors are $\{1,1.25,1.5\}$ (small) and $\{1,1.25\}$ (large).

\begin{table}[h]
\centering
\caption{Average price of sequentiality (PoS) and number of excess hubs by time flexibility}
\label{tab:pos-flexibility}
\begin{tabular}{@{}lccccc@{}}
\toprule
 & \multicolumn{2}{c}{Small network ($n=6$)} & & \multicolumn{2}{c}{Large network ($n=4$)} \\
\cmidrule(lr){2-3} \cmidrule(l){5-6}
Time flexibility & PoS (\%) & Excess hubs & & PoS (\%) & Excess hubs \\ \midrule
Low ($TW=0.25$)    & 1.78 & 4.2 & & 1.60 & 4.0 \\
Medium ($TW=0.50$) & 0.56 & 1.8 & & 0.55 & 3.0 \\
High ($TW=0.75$)   & 0.49 & 1.7 & & 0.12 & 2.5 \\ \midrule
All instances      & 0.94 & 2.6 & & 0.76 & 3.2 \\ \bottomrule
\end{tabular}
\end{table}

\begin{result}[Price of Sequentiality]
Sequential planning costs more than integrated planning by 0.94\% on average for the small instances and 0.76\% for the large instances, as sequential planning overestimates the benefit of opened stations.
The objective differences decrease with commodity time window.
\end{result}


Two effects govern the price of sequentiality: First, sequential decision making naturally introduces an error. Second, while the integrated approach performs well, it introduces a heuristic error, whereas the hub decision in the sequential approach is solved to optimality. As Table~\ref{tab:pos-flexibility} shows, the price of sequentiality is higher for the smaller instances than for the larger ones. This is mainly due to errors induced by sequential decision-making: 2 of 18 instances use no train services, so no hubs are upgraded. Naturally, these are the instances where the price of sequentiality is highest. In these instances, the number of upgraded hubs differs most between the sequential and integrated approaches.


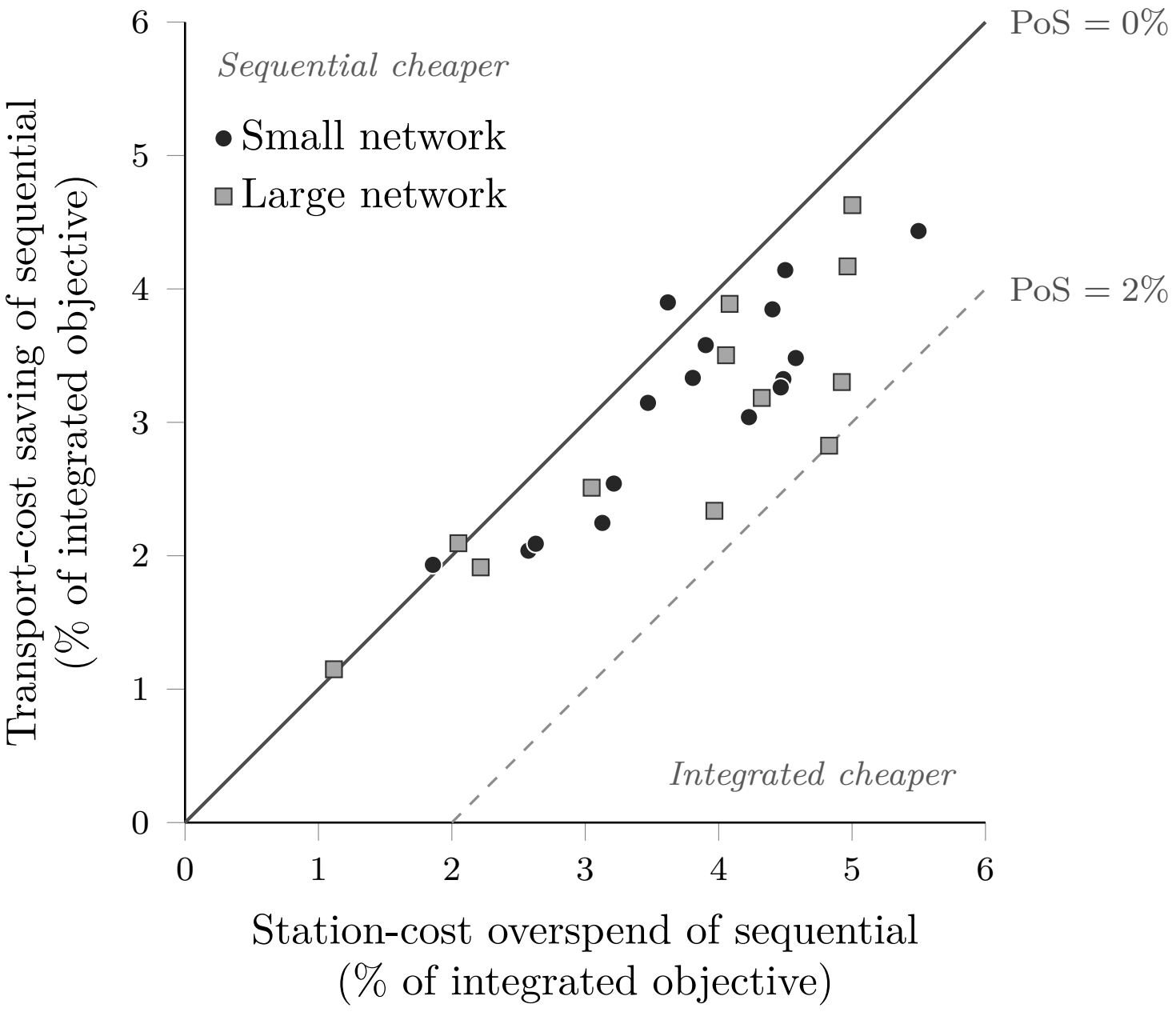
\begin{figure}[h!]
\centering
\begin{tikzpicture}
\begin{axis}[
    width=8.2cm, height=8.2cm,
    axis lines=left,
    axis line style={-, line width=0.5pt},
    xmin=0, xmax=6, ymin=0, ymax=6,
    xtick={0,1,...,6}, ytick={0,1,...,6},
    enlargelimits=false, clip=false,
    tick align=outside,
    ticklabel style={font=\scriptsize},
    label style={font=\footnotesize},
    xlabel={Station-cost overspend of sequential\\(\% of integrated objective)},
    ylabel={Transport-cost saving of sequential\\(\% of integrated objective)},
    xlabel style={align=center}, ylabel style={align=center},
    legend style={at={(0.02,0.90)}, anchor=north west, draw=none, fill=none,
                  font=\footnotesize, row sep=1pt},
    legend cell align=left,
]
  \addplot[black!70, line width=0.8pt, domain=0:6, samples=2, forget plot] {x};
  \addplot[black!45, dashed, line width=0.6pt, domain=2:6, samples=2, forget plot] {x-2};
  \node[anchor=west, font=\scriptsize, text=black!70] at (axis cs:6.05,6) {PoS $=0\%$};
  \node[anchor=west, font=\scriptsize, text=black!70] at (axis cs:6.05,4) {PoS $=2\%$};

  \node[anchor=north west, font=\scriptsize\itshape, text=black!65] at (axis cs:0.1,5.9) {Sequential cheaper};
  \node[anchor=south east, font=\scriptsize\itshape, text=black!65] at (axis cs:5.9,0.1) {Integrated cheaper};

  \addplot[only marks, mark=*, mark size=2.1pt,
           mark options={fill=black!85, draw=white, line width=0.4pt}] coordinates {
      (4.485,3.324)  
      (5.498,4.434)  
      (3.128,2.246)  
      (3.806,3.333)  
      (4.465,3.262)  
      (3.214,2.541)  
      (3.903,3.579)  
      (4.578,3.482)  
      (3.470,3.146)  
      (4.227,3.039)  
      (3.619,3.899)  
      (4.403,3.847)  
      (2.574,2.038)  
      (1.858,1.932)  
      (4.499,4.141)  
      (2.629,2.090)  
  };
  \addlegendentry{Small network}

  \addplot[only marks, mark=square*, mark size=1.9pt,
           mark options={fill=black!35, draw=black!80, line width=0.4pt}] coordinates {
      (4.923,3.302)  
      (4.828,2.825)  
      (3.048,2.510)  
      (4.966,4.169)  
      (2.049,2.094)  
      (5.002,4.628)  
      (4.323,3.183)  
      (3.968,2.337)  
      (2.216,1.913)  
      (4.055,3.503)  
      (1.116,1.149)  
      (4.082,3.888)  
  };
  \addlegendentry{Large network}
\end{axis}
\end{tikzpicture}
\caption{Station-cost overspend and transport-cost saving of sequential planning relative to integrated planning, per instance. }
\label{fig:pos-decomposition}
\end{figure}


Figure~\ref{fig:pos-decomposition} decomposes the objective difference into ($i$) the additional station-upgrade cost of sequential planning and ($ii$) the corresponding transportation-related cost savings, both measured relative to the integrated objective. The plot also includes reference lines for PoS levels of 0\% and 2\%. Points below a PoS line indicate that the additional station costs are not fully offset by transportation savings from opening extra hubs. We report results for both the small and large instances, excluding two small-network outliers with PoS values of 3.79\% and 3.18\%. In these cases, integrated planning opens no hubs, which yields station-cost overspends of 17.6\% and 17.7\% under sequential planning. A small number of points lie above the reference lines due to heuristic solution error.

PoS reflects two opposing effects. These include the additional station upgrade costs incurred under sequential planning and the transportation-cost savings (fixed plus flow) that these extra hubs enable. Because the flat model ignores time, it overstates transportation savings by underestimating transportation costs. This underestimation affects both cost components. For fixed costs, the flat model implicitly assumes that a single service between any pair of stations can carry all commodities over the entire planning horizon, whereas under a schedule, two commodities can share a vehicle only if they are at the same station in the same time period. For flow costs, the flat model routes each commodity along its cheapest physical path, which may no longer be available once departure times are fixed: to use an existing service, a commodity may need to wait or take a longer itinerary. In the subsequent scheduling phase, sequential planning can recover part of the anticipated transportation savings by explicitly optimizing consolidation and departure times in the chosen hub set.

\begin{figure}[htbp]
\centering
\definecolor{cfA}{RGB}{68,1,84}
\definecolor{cfB}{RGB}{68,59,132}
\definecolor{cfC}{RGB}{47,108,142}
\definecolor{cfD}{RGB}{31,150,139}
\definecolor{cfE}{RGB}{68,191,112}
\begin{tikzpicture}
\begin{axis}[
    width=12.5cm, height=6.5cm,
    axis lines=left,
    axis line style={-, line width=0.5pt},
    enlargelimits=false, clip=false,
    xmin=0, xmax=0.80,
    xtick={0,0.125,0.25,0.375,0.5,0.625,0.75},
    xticklabels={0,0.125,0.25,0.375,0.5,0.625,0.75},
    ymin=0, ymax=9.6, ytick={0,2,4,6,8},
    xticklabel style={font=\scriptsize},
    yticklabel style={font=\scriptsize},
    label style={font=\footnotesize},
    xlabel={TW},
    ylabel={$PoS$},
    tick align=outside,
    line width=0.8pt,
    mark size=1.7pt,
    legend columns=5,
    legend style={at={(0.5,-0.24)}, anchor=north,
                  draw=black, fill=white, line width=0.4pt,
                  font=\footnotesize, inner sep=4pt,
                  /tikz/every even column/.append style={column sep=8pt}},
]
    \addplot[cfA, solid, mark=*] coordinates {(0.125,2.34) (0.25,1.15) (0.375,1.14) (0.5,0.86) (0.625,0.81) (0.75,0.66)};
    \addlegendentry{Cost = 1}
    \addplot[cfB, dashed, mark=square*, mark options={solid}] coordinates {(0.125,3.88) (0.25,1.06) (0.375,0.92) (0.5,0.55) (0.625,0.48) (0.75,0.26)};
    \addlegendentry{Cost = 1.25}
    \addplot[cfC, dashdotted, mark=triangle*, mark options={solid}] coordinates {(0.125,6.80) (0.25,3.76) (0.375,1.87) (0.5,1.19) (0.625,1.28) (0.75,1.05)};
    \addlegendentry{Cost = 1.5}
    \addplot[cfD, dotted, mark=diamond*, mark options={solid}] coordinates {(0.125,7.93) (0.25,5.38) (0.375,3.37) (0.5,1.20) (0.625,0.97) (0.75,0.77)};
    \addlegendentry{Cost = 1.75}
    \addplot[cfE, densely dashdotdotted, mark=triangle*, mark options={solid, rotate=180}] coordinates {(0.125,9.01) (0.25,6.65) (0.375,4.54) (0.5,2.67) (0.625,1.56) (0.75,0.31)};
    \addlegendentry{Cost = 2}
\end{axis}
\end{tikzpicture}
\caption{Price of sequentiality $PoS$ on the small instances with
$|K|=300$, as a function of time-window flexibility (TW), for hub unit cost factors
from $1$ to $2$.}
\label{fig:sensitivity}
\end{figure}
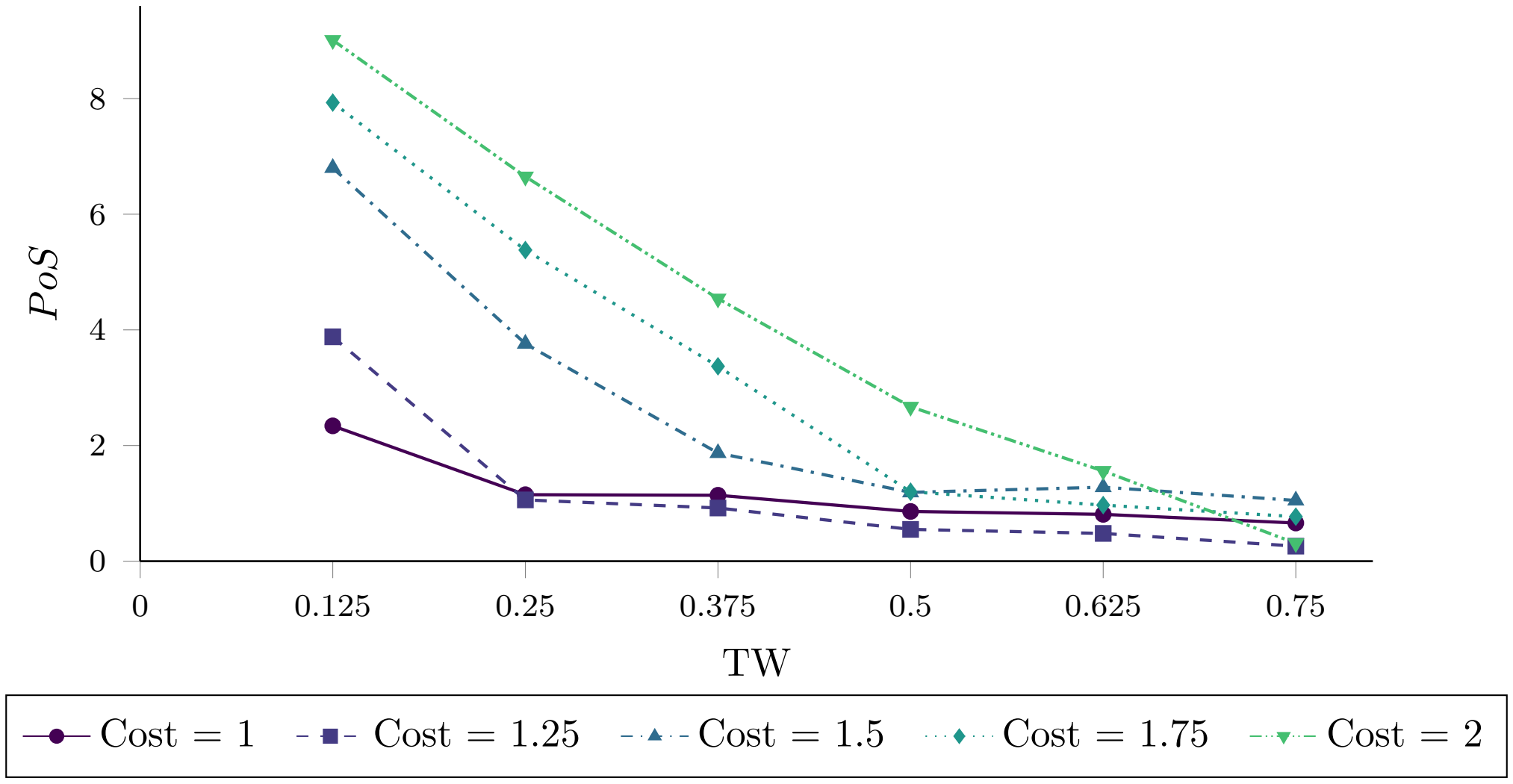

Sequential planning approaches integrated planning as commodity time windows widen. Without time windows, commodities can wait at the hub until they can be consolidated onto a single vehicle. Time therefore no longer constrains consolidation and departure decisions, which aligns with the assumptions of the flat model. Consistent with this intuition, the PoS decreases as time window flexibility increases. This trend appears in the averages in Table~\ref{tab:pos-flexibility} and also holds in 16 of the 18 small instances and in all 12 large instances (Tables~\ref{tab:pos-instances-small} and~\ref{tab:pos-instances-large}). To quantify how PoS varies with time-window width (TW), we conduct a sensitivity analysis on the small instances with 300 commodities and consider hub cost factors of 1.75 and 2.0. Figure~\ref{fig:sensitivity} summarizes results across five hub-cost settings and multiple flexibility levels. Overall, PoS decreases as TW widens, from at most $9.01\%$ at $\mathrm{TW}=0.125$ to at most $1.05\%$ at $\mathrm{TW}=0.75$. When the hub cost factor equals 2.0, the decline is steeper because the integrated solution remains all-direct (no stations are upgraded), whereas the sequential solution benefits more from the additional consolidation opportunities.

\begin{result}[Modal shift]
The modal shift, the share of commodities that travel by train on at least one leg, increases with time window width and decreases with hub opening costs.
\end{result}

\begin{table}[h!]
\centering
\begin{tabular}{@{}cc ccc@{}}
\toprule
Network & Hub cost & TW $=0.25$ & TW $=0.5$ & TW $=0.75$ \\
\midrule
\multirow{3}{*}{Small} & 1 & 71.3 (6) & 81.0 (6.5) & 84.7 (7) \\
 & 1.25 & 68.5 (5.5) & 80.1 (6) & 83.2 (6) \\
 & 1.5 & 0.0 (0) & 80.1 (6) & 83.1 (6) \\
\midrule
\multirow{2}{*}{Large} & 1 & 64.1 (8) & 79.1 (10) & 83.5 (11) \\
 & 1.25 & 64.0 (8) & 70.9 (8) & 72.3 (8) \\
\bottomrule
\end{tabular}
\caption{Modal shift (\%) under integrated planning, with the average number of upgraded hubs in parentheses, averaged over the instances of each network and hub cost factor.}
\label{tab:modal-shift}
\end{table}


Table~\ref{tab:modal-shift} reports the average modal shift and the number of upgraded hubs aggregating 300 and 500 commodities (small network) and 3{,}000 and 5{,}000 commodities (large network). The paragraphs below examine how the time window and hub costs influence the modal shift.

For a fixed hub cost, the modal shift increases with the TW in every setting. Two effects drive this pattern. First, wider windows give commodities enough slack to absorb both the detour through a station and the waiting time for a consolidated train departure. This effect is visible in the large network with hub cost 1.25: with eight hubs throughout, the modal shift rises from 64.0\% to 70.9\% and then to 72.3\%. Second, wider windows increase consolidation savings, making upgrading additional stations worthwhile. For example, with hub cost 1, the large network expands from 8 to 11 hubs and the modal shift rises from 64.1\% to 83.5\%.

For a fixed window width, a higher hub cost reduces the modal shift only if it reduces the number of upgraded hubs. This is because the hub cost was not part of the scheduling decisions. When the hub count is unchanged, the modal shift remains very similar (e.g. 64.1\% versus 64.0\% in the large network at $\mathrm{TW}=0.25$). When the number of hubs decreases, the commodities previously served by the closed stations revert to direct trucking. For instance, in the large network at $\mathrm{TW}=0.75$, reducing the number of hubs from 11 to 8 reduces the modal shift by 11.2 percentage points. In the extreme case (small network, hub cost 1.5, $\mathrm{TW}=0.25$), no station is upgraded and all commodities travel by truck.

\begin{result}[Network expansion]
    On the small network, as time windows widen, integrated planning retains the stations upgraded under tight time windows and adds stations whose consolidation savings now cover their upgrade cost. The large network instances show the same pattern.
\end{result}

\tikzset{
  raillink/.style   ={draw=black!22, line width=0.4pt},
  activelink/.style ={draw=black!85, line width=1.0pt},
  cand/.style       ={regular polygon, regular polygon sides=3, draw=black!35,
                      fill=white, inner sep=0pt, minimum size=3.4pt},
  base/.style       ={regular polygon, regular polygon sides=3, draw=blue!60!black,
                      fill=blue!25, line width=0.6pt, inner sep=0pt, minimum size=5.4pt},
  added/.style      ={regular polygon, regular polygon sides=3, draw=orange!80!black,
                      fill=orange!45, line width=0.8pt, inner sep=0pt, minimum size=5.8pt},
}
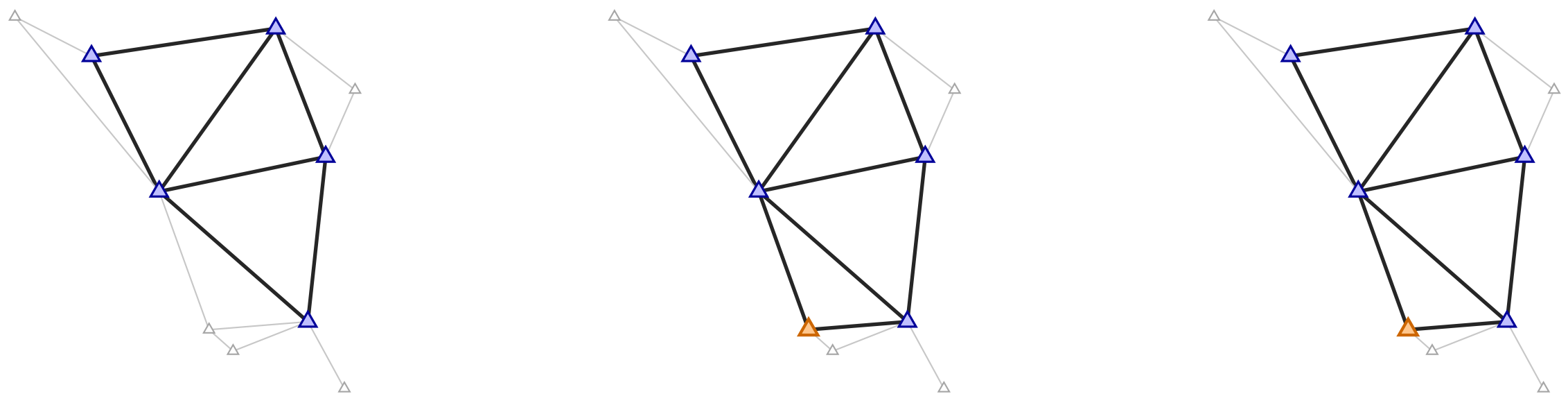
\begin{figure}[htbp]
\centering
\begin{subfigure}[b]{0.31\textwidth}
\centering
\begin{tikzpicture}[scale=0.85]
  \useasboundingbox (-0.60,0.0) rectangle (5.10,5.75);
  \draw[activelink] (3.14, 4.46) -- (3.7, 3.02);
  \draw[activelink] (3.14, 4.46) -- (1.07, 4.15);
  \draw[activelink] (3.14, 4.46) -- (1.83, 2.63);
  \draw[raillink] (3.14, 4.46) -- (4.03, 3.77);
  \draw[raillink] (2.66, 0.84) -- (2.39, 1.08);
  \draw[raillink] (2.66, 0.84) -- (3.5, 1.17);
  \draw[activelink] (3.7, 3.02) -- (3.5, 1.17);
  \draw[activelink] (3.7, 3.02) -- (1.83, 2.63);
  \draw[raillink] (3.7, 3.02) -- (4.03, 3.77);
  \draw[raillink] (3.91, 0.42) -- (3.5, 1.17);
  \draw[raillink] (2.39, 1.08) -- (3.5, 1.17);
  \draw[raillink] (2.39, 1.08) -- (1.83, 2.63);
  \draw[activelink] (1.07, 4.15) -- (1.83, 2.63);
  \draw[raillink] (1.07, 4.15) -- (0.21, 4.59);
  \draw[activelink] (3.5, 1.17) -- (1.83, 2.63);
  \draw[raillink] (1.83, 2.63) -- (0.21, 4.59);
  \node[base] (n4) at (3.14,4.46) {};
  \node[cand] (n9) at (2.66,0.84) {};
  \node[base] (n14) at (3.7,3.02) {};
  \node[cand] (n19) at (3.91,0.42) {};
  \node[cand] (n24) at (2.39,1.08) {};
  \node[base] (n29) at (1.07,4.15) {};
  \node[base] (n34) at (3.5,1.17) {};
  \node[base] (n39) at (1.83,2.63) {};
  \node[cand] (n44) at (0.21,4.59) {};
  \node[cand] (n49) at (4.03,3.77) {};
\end{tikzpicture}
\caption{$\mathrm{TW}=0.25$}
\label{fig:case-flows-added-cf125-tw025}
\end{subfigure}\hfill
\begin{subfigure}[b]{0.31\textwidth}
\centering
\begin{tikzpicture}[scale=0.85]
  \useasboundingbox (-0.60,0.0) rectangle (5.10,5.75);
  \draw[activelink] (3.14, 4.46) -- (3.7, 3.02);
  \draw[activelink] (3.14, 4.46) -- (1.07, 4.15);
  \draw[activelink] (3.14, 4.46) -- (1.83, 2.63);
  \draw[raillink] (3.14, 4.46) -- (4.03, 3.77);
  \draw[raillink] (2.66, 0.84) -- (2.39, 1.08);
  \draw[raillink] (2.66, 0.84) -- (3.5, 1.17);
  \draw[activelink] (3.7, 3.02) -- (3.5, 1.17);
  \draw[activelink] (3.7, 3.02) -- (1.83, 2.63);
  \draw[raillink] (3.7, 3.02) -- (4.03, 3.77);
  \draw[raillink] (3.91, 0.42) -- (3.5, 1.17);
  \draw[activelink] (2.39, 1.08) -- (3.5, 1.17);
  \draw[activelink] (2.39, 1.08) -- (1.83, 2.63);
  \draw[activelink] (1.07, 4.15) -- (1.83, 2.63);
  \draw[raillink] (1.07, 4.15) -- (0.21, 4.59);
  \draw[activelink] (3.5, 1.17) -- (1.83, 2.63);
  \draw[raillink] (1.83, 2.63) -- (0.21, 4.59);
  \node[base] (n4) at (3.14,4.46) {};
  \node[cand] (n9) at (2.66,0.84) {};
  \node[base] (n14) at (3.7,3.02) {};
  \node[cand] (n19) at (3.91,0.42) {};
  \node[added] (n24) at (2.39,1.08) {};
  \node[base] (n29) at (1.07,4.15) {};
  \node[base] (n34) at (3.5,1.17) {};
  \node[base] (n39) at (1.83,2.63) {};
  \node[cand] (n44) at (0.21,4.59) {};
  \node[cand] (n49) at (4.03,3.77) {};
\end{tikzpicture}
\caption{$\mathrm{TW}=0.5$}
\label{fig:case-flows-added-cf125-tw05}
\end{subfigure}\hfill
\begin{subfigure}[b]{0.31\textwidth}
\centering
\begin{tikzpicture}[scale=0.85]
  \useasboundingbox (-0.60,0.0) rectangle (5.10,5.75);
  \draw[activelink] (3.14, 4.46) -- (3.7, 3.02);
  \draw[activelink] (3.14, 4.46) -- (1.07, 4.15);
  \draw[activelink] (3.14, 4.46) -- (1.83, 2.63);
  \draw[raillink] (3.14, 4.46) -- (4.03, 3.77);
  \draw[raillink] (2.66, 0.84) -- (2.39, 1.08);
  \draw[raillink] (2.66, 0.84) -- (3.5, 1.17);
  \draw[activelink] (3.7, 3.02) -- (3.5, 1.17);
  \draw[activelink] (3.7, 3.02) -- (1.83, 2.63);
  \draw[raillink] (3.7, 3.02) -- (4.03, 3.77);
  \draw[raillink] (3.91, 0.42) -- (3.5, 1.17);
  \draw[activelink] (2.39, 1.08) -- (3.5, 1.17);
  \draw[activelink] (2.39, 1.08) -- (1.83, 2.63);
  \draw[activelink] (1.07, 4.15) -- (1.83, 2.63);
  \draw[raillink] (1.07, 4.15) -- (0.21, 4.59);
  \draw[activelink] (3.5, 1.17) -- (1.83, 2.63);
  \draw[raillink] (1.83, 2.63) -- (0.21, 4.59);
  \node[base] (n4) at (3.14,4.46) {};
  \node[cand] (n9) at (2.66,0.84) {};
  \node[base] (n14) at (3.7,3.02) {};
  \node[cand] (n19) at (3.91,0.42) {};
  \node[added] (n24) at (2.39,1.08) {};
  \node[base] (n29) at (1.07,4.15) {};
  \node[base] (n34) at (3.5,1.17) {};
  \node[base] (n39) at (1.83,2.63) {};
  \node[cand] (n44) at (0.21,4.59) {};
  \node[cand] (n49) at (4.03,3.77) {};
\end{tikzpicture}
\caption{$\mathrm{TW}=0.75$}
\label{fig:case-flows-added-cf125-tw075}
\end{subfigure}
\caption{Station networks from integrated planning on the small network with 300 commodities and a hub cost factor of 1.25, for increasing time-window flexibility. }
\label{fig:case-flows-added-cf125}
\end{figure}

We observe that stations are added to the existing upgraded network as commodity time window increases. Figure \ref{fig:case-flows-added-cf125} illustrates a small network with 300 commodities and a hub cost factor of 1.25. With $\mathrm{TW}=0.5$ and $\mathrm{TW}=0.75$, the upgraded stations include those from $\mathrm{TW}=0.25$ (in blue) and add further stations (in orange). For the remaining instances, \ref{app:station_plots} reports the same style of plots. In all configurations shown, stations upgraded under the tightest time windows remain upgraded as windows widen. Whether stations are added depends on the hub cost relative to the consolidation savings.

In a tight time window, the upgraded network mainly serves commodities with long direct road distances when they have sufficient slack. As time windows widen, additional consolidation savings become feasible because commodities can wait longer at stations or take longer detours to share train services. This extra flexibility can also justify upgrading additional stations. However, in a tight window, some stations are not upgraded because their potential commodities can reach their destination only by skipping the waiting required for consolidation. 

We quantify the effect as follows. For each commodity that uses an added station (as an access or egress station) at $\mathrm{TW}=[0.5,0.75]$, we compare its $\mathrm{TW}=0.25$ due time against (i) the fastest travel time through the same access/egress stations with no waiting and (ii) the actual travel time in the wider-window solution, including waiting. A commodity cannot use the station at $\mathrm{TW}=0.25$ if even (i) exceeds its due time. It can use the station only without consolidation waiting if (i) fits but (ii) does not. This is consistent with these stations not collecting enough consolidated freight to cover their upgrade cost under tight windows. In small instances in $\mathrm{TW}=0.25$, 5--15\% of the commodities that use the added stations in wider windows cannot reach their destination via those stations in time, and another 44--67\% can reach their destination via those stations only if they do not wait to consolidate (as they do under wider time windows). The tight window therefore reduces the volume that can be consolidated through these stations, so the station is not upgraded. A similar trend holds for large instances: 6--12\% of commodities cannot reach the destination through those stations in time, while 48--62\% can reach them only without the waiting time used for consolidation under wider windows.

Because our algorithm routes freight on the physical rail network, where freight can pass through only upgraded stations, nesting could in principle stem from this restriction. We therefore compare our solutions with Gurobi's for the small instances in Section~\ref{subsec:bench_ssnd_h}. Gurobi solves the model on the complete station network, where trains may also pass through stations that are not upgraded, and reaches an optimality gap of at most 0.65\% at $\mathrm{TW}=0.25$ and $\mathrm{TW}=0.5$. Table~\ref{tab:upgrade_decisions} in \ref{app:station_table} reports the upgraded stations of both methods, which largely coincide. In all five instances in which Gurobi upgrades stations at $\mathrm{TW}=0.25$, these stations remain upgraded at $\mathrm{TW}=0.5$; in the four instances without upgraded stations at $\mathrm{TW}=0.25$, Gurobi upgrades six or seven stations at $\mathrm{TW}=0.5$. Gurobi never closes a station as time windows widen. The nesting pattern is therefore not an artifact of our heuristic or of its restriction to the physical rail network, at least for the small instances.

\section{Conclusions}\label{sec:conclusion}

We studied an intermodal hub network design problem that explicitly models vehicle departure times and capacity. Incorporating time windows ensures that each OD commodity can be delivered on time and enables a more accurate assessment of consolidation benefits. The MILP is formulated by the extension of the SSNDP model by integrating station upgrade decisions. To solve large-scale instances, we develop a consolidation-based ALNS. Savings-based constructive heuristics determine which stations to upgrade, while the destroy-and-repair process refines and improves the routing and consolidation decisions.
%
%
Its main engine is a consolidation-based labeling algorithm that inserts commodities one at a time while tracking feasible vehicle consolidations. Using this framework, we quantify the value of integrated planning relative to sequential planning.

Our results show that sequential planning opens more hubs than integrated planning because it overestimates hub-induced transportation cost savings by ignoring timing.
Moreover, we found that the modal shift increases with commodity time window and declines with hub opening cost only if fewer hubs are upgraded.
As time windows widen, integrated solutions tend to retain the tight-window station network and add a few stations on top of it. 
The proposed method solves SS-H-NDP instances with up to 5,000 commodities and 480 time periods, while the consolidation-based labeling algorithm is effective for both our problem and standard scheduled service network design.

\rev{\section*{Acknowledgments}%
The first author expresses profound gratitude to the Royal Thai Government for providing the PhD scholarship at Eindhoven University of Technology. This work used the Dutch national e-infrastructure with the support of the SURF Cooperative using NWO/EINF-grant [EINF-15688].}

\bibliographystyle{elsarticle-harv} 
\bibliography{cas-refs}

\clearpage
\appendix
\section{Consolidation-based labeling algorithm}
\label{app:pseudocode}
\begin{algorithm}
\caption{Consolidation-based labeling algorithm}
\label{alg:1}
\renewcommand{\algorithmicrequire}{\textbf{Input:}}
\renewcommand{\algorithmicensure}{\textbf{Output:}}
\begin{algorithmic}[1]
\Require Network $\mathscr{G}_k=(\mathscr{N}_k,\mathscr{A}_k)$; Incumbent
  consolidations $\Omega$ , Commodity $k$ 
\Ensure Minimum-cost label at $D(k)$, or none
\State $L_0\gets(O(k),\,o(k),\,0,\,\emptyset,\,\text{null},\,\text{null})$;
  \ $\mathcal{U}\gets\{L_0\}$; \ $\mathcal{L}_{O(k)}\gets\{L_0\}$ and
  $\mathcal{L}_i\gets\emptyset$ for all $i\in\mathscr{N}_k\setminus\{O(k)\}$
\While{$\mathcal{U}\neq\emptyset$}
  \State Remove from $\mathcal{U}$ a label $L=(i,t,c,\mathcal{V},\chi,L^{-})$
    with minimum $t$
    \LineComment{Path extension step}
  \State $\mathcal{E}\gets\emptyset$
  \ForEach{arc $a=(i,j)\in\mathscr{A}_k$ with $i\neq D(k)$}
    \LineComment{Open a new consolidation on arc $a$}
\rev{    
\State $\mathcal{V}'\gets\mathcal{V}$
\State Add $(j,\ t+\tau_a,\ c+f_a+c_a^k d^k,\ \mathcal{V}',\ \text{null},\ L)$
  to $\mathcal{E}$}
    \LineComment{Join an incumbent consolidation on arc $a$}
    \ForEach{$\omega\in\Omega_a$ that is \textsc{feasible} by $L$\,$^{(a)}$}
        \rev{\State $\mathcal{V}'\gets\mathcal{V}\cup\{g(\omega)\}$
\State Add $(j,\ \max\{t,\alpha_\omega\}+\tau_a,\ c+c_a^k d^k,\
  \mathcal{V}',\ \omega,\ L)$ to $\mathcal{E}$
    \EndForEach
  \EndForEach}
  \LineComment{Dominance step}
\ForEach{$L'=(j,t',c',\mathcal{V}',\chi',L)\in\mathcal{E}$ with $t'\le d(k)$}
    \If{no label in $\mathcal{L}_j$ \textsc{dominates} $L'$\,$^{(b)}$}
      \State Remove from $\mathcal{L}_j$ and $\mathcal{U}$ every label
        dominated by $L'$
      \State Add $L'$ to $\mathcal{L}_j$ and $\mathcal{U}$
    \EndIf
  \EndForEach
\EndWhile
\State \Return the minimum-cost label in $\mathcal{L}_{D(k)}$
  (none if $\mathcal{L}_{D(k)}=\emptyset$)
\end{algorithmic}
\vspace{2pt}\hrule\vspace{4pt}
{\footnotesize
\rev{\noindent$^{(a)}$ $\omega$ is \textsc{feasible} by $L$ if (i) $\omega$ has
sufficient residual capacity for $d^k$; (ii) $t\le\beta_\omega$; and (iii)
$g(\omega)\notin\mathcal{V}$, or $\chi\neq\text{null}$ and
$\omega\in\delta^{+}(\chi)$.}\\
$^{(b)}$ $L_1$ \textsc{dominates} $L_2$ at the same node if $t_1\le t_2$ and
$c_1\le c_2$, with at least one inequality strict.\par}
\end{algorithm}
\clearpage

\section{Saving-based station selection}
\label{app:alg_savings}
\begin{algorithm}
\caption{Savings-based station selection}
\label{alg:savings}
\begin{algorithmic}[1]
\renewcommand{\algorithmicrequire}{\textbf{Input:}}
\renewcommand{\algorithmicensure}{\textbf{Output:}}
\Require Commodities $\mathscr{K}$, candidate stations $\mathscr{H}^{\text{PH}}$
\Ensure  Upgraded stations $\mathscr{H}^{+}$ and a time-feasible solution $S$
\Statex
\LineComment{Step 1: initial solution with every station upgraded}
\State $\mathscr{H}^{+} \gets \mathscr{H}^{\text{PH}}$
\State $S \gets$ insert $\mathscr{K}$ via $\mathscr{H}^{+}$ in ascending relative slack \Comment{Algorithm~\ref{alg:1}}
\State $\mathscr{H}^{+} \gets \mathscr{H}^{+} \setminus \{\, j : K_j = \emptyset \,\}$
      \Comment{close stations without flow}
\Statex
\Repeat
  \State $Z \gets z(S)$;\quad $\textit{closed} \gets \textbf{false}$
  \LineComment{Step 2: rank upgraded stations by estimated saving}
  \State $\hat{\Delta}_j \gets c_j - \sum_{k\in K_j}\bigl(C_k^{\text{dir}} - C_k\bigr)$ for all $j \in \mathscr{H}^{+}$
  \LineComment{Step 3: evaluate closures by realized saving, first improvement}
  \ForEach{$j \in \mathscr{H}^{+}$ in non-increasing order of $\hat{\Delta}_j$}
    \State $S' \gets S$ without the paths of $K_j$;\quad $\mathscr{H}' \gets \mathscr{H}^{+} \setminus \{j\}$
    \State $S' \gets$ reinsert $K_j$ into $S'$ via $\mathscr{H}'$ in ascending relative slack
    \If{some $k \in K_j$ could not be inserted}
      \State \textbf{continue} \Comment{closure of $j$ is infeasible}
    \EndIf
    \State $\mathscr{H}' \gets \mathscr{H}' \setminus \{\, i : K_i(S') = \emptyset \,\}$
    \State $\Delta_j \gets Z - z(S')$
    \If{$\Delta_j > 0$}
      \State $S \gets S'$;\quad $\mathscr{H}^{+} \gets \mathscr{H}'$;\quad $\textit{closed} \gets \textbf{true}$
      \State \textbf{break}
    \EndIf
  \EndForEach
\Until{\textbf{not} \textit{closed}} \Comment{Step 4: repeat on the new incumbent}
\State \Return $(\mathscr{H}^{+}, S)$
\end{algorithmic}
\end{algorithm}

\clearpage

\section{Detailed results on benchmarking results on SSNDP and SS-H-NDP instances}
\label{app:bench_ssnd}

\rev{This appendix contains the complete computational results. Tables \ref{tab:bench-small} and \ref{tab:bench-large} report the benchmarking results for the SSNDP problem in Section \ref{subsec:bench_ssnd}. For scaling purposes, the objective values for the small instances are multiplied by $10^5$, whereas those for the large instances are multiplied by $10^6$. Tables \ref{tab:bench-small-hub} and \ref{tab:bench-large-hub} provide detailed benchmarking results for the SS-H-NDP instances in Section \ref{subsec:bench_ssnd_h}; their objective values are multiplied by $10^6$.}

\begin{table}[h!]
\centering
\caption{Results for SSND small instances}
\label{tab:bench-small}
\resizebox{\textwidth}{!}{%
\begin{tabular}{@{}lrrrlrrrrrrrrr@{}}
\toprule
 & \multicolumn{3}{c}{Construction} &  & \multicolumn{5}{c}{ALNS} & \multicolumn{1}{l}{} & \multicolumn{3}{c}{Gurobi} \\ \cmidrule(lr){2-4} \cmidrule(lr){6-10} \cmidrule(l){12-14} 
\multicolumn{1}{c}{Instance} & \multicolumn{1}{c}{objective} & \multicolumn{1}{c}{time(s)} & \multicolumn{1}{c}{\%} & \multicolumn{1}{c}{} & \multicolumn{1}{c}{mean} & \multicolumn{1}{c}{best} & \multicolumn{1}{c}{std.} & \multicolumn{1}{c}{time(s)} & \multicolumn{1}{c}{\%} & \multicolumn{1}{c}{} & \multicolumn{1}{c}{objective} & \multicolumn{1}{c}{MIPGAP} & \multicolumn{1}{c}{time(s)} \\ \midrule
100\_0.25 & 9.49 & 0.04 & 0.13 &  & 9.48 & 9.48 & 0.03\% & 106 & 0.00 &  & 9.48 & 0.00\% & 25 \\
100\_0.5 & 9.18 & 0.05 & 1.58 &  & 9.05 & 9.05 & 0.00\% & 149 & 0.06 &  & 9.04 & 0.00\% & 823 \\
100\_0.75 & 9.06 & 0.07 & 1.71 &  & 8.91 & 8.91 & 0.03\% & 170 & 0.02 &  & 8.91 & 2.32\% & 10800 \\
200\_0.25 & 18.98 & 0.13 & 0.61 &  & 18.88 & 18.88 & 0.01\% & 305 & 0.08 &  & 18.86 & 0.00\% & 149 \\
200\_0.5 & 18.22 & 0.16 & 2.14 &  & 17.86 & 17.85 & 0.02\% & 452 & 0.13 &  & 17.83 & 3.30\% & 10800 \\
200\_0.75 & 17.72 & 0.17 & 1.55 &  & 17.34 & 17.33 & 0.02\% & 457 & -0.66 &  & 17.45 & 10.09\% & 10800 \\
300\_0.25 & 27.85 & 0.23 & 1.21 &  & 27.57 & 27.56 & 0.02\% & 694 & 0.19 &  & 27.52 & 0.03\% & 10800 \\
300\_0.5 & 26.54 & 0.29 & 2.13 &  & 26.01 & 26.01 & 0.01\% & 850 & 0.09 &  & 25.99 & 2.90\% & 10800 \\
300\_0.75 & 25.58 & 0.32 & 1.23 &  & 25.08 & 25.07 & 0.04\% & 977 & -0.77 &  & 25.27 & 8.76\% & 10800 \\
400\_0.25 & 36.35 & 0.37 & 1.18 &  & 36.00 & 35.99 & 0.02\% & 1200 & 0.22 &  & 35.93 & 0.00\% & 300 \\
400\_0.5 & 34.35 & 0.45 & 2.27 &  & 33.60 & 33.58 & 0.04\% & 1347 & 0.03 &  & 33.59 & 2.31\% & 10800 \\
400\_0.75 & 33.47 & 0.52 & 2.37 &  & 32.51 & 32.50 & 0.03\% & 1734 & -0.57 &  & 32.70 & 10.08\% & 10800 \\
500\_0.25 & 45.35 & 0.55 & 1.31 &  & 44.80 & 44.78 & 0.02\% & 1737 & 0.09 &  & 44.76 & 0.00\% & 366 \\
500\_0.5 & 42.75 & 0.66 & 1.62 &  & 41.99 & 41.95 & 0.07\% & 2175 & -0.19 &  & 42.07 & 2.73\% & 10800 \\
500\_0.75 & 41.66 & 1.02 & 1.73 &  & 40.67 & 40.63 & 0.08\% & 3303 & -0.70 &  & 40.96 & 10.04\% & 10800 \\ \bottomrule
\end{tabular}%
}
\end{table}

\begin{table}[H]
\centering
\caption{Results for SSND large instances}
\label{tab:bench-large}
\resizebox{\textwidth}{!}{%
\begin{tabular}{lrrrlrrrrrlrrr}
\hline
 & \multicolumn{3}{c}{Construction} &  & \multicolumn{5}{c}{ALNS} &  & \multicolumn{3}{c}{Gurobi} \\ \cline{2-4} \cline{6-10} \cline{12-14} 
\multicolumn{1}{c}{Instance} & \multicolumn{1}{c}{objective} & \multicolumn{1}{c}{time(s)} & \multicolumn{1}{c}{\%} &  & \multicolumn{1}{c}{mean} & \multicolumn{1}{c}{best} & \multicolumn{1}{c}{std.} & \multicolumn{1}{c}{time(s)} & \multicolumn{1}{c}{\%} &  & \multicolumn{1}{c}{objective} & \multicolumn{1}{c}{MIPGAP} & \multicolumn{1}{c}{time(s)} \\ \hline
1000\_0.25 & 17.12 & 3 & 1.56 &  & 16.91 & 16.90 & 0.03\% & 1455 & 0.30 &  & 16.86 & 2.70\% & 21600 \\
1000\_0.5 & 16.22 & 4 & 0.04 &  & 15.91 & 15.91 & 0.04\% & 2048 & -1.85 &  & 16.21 & 11.77\% & 21600 \\
1000\_0.75 & 15.81 & 6 & -1.04 &  & 15.49 & 15.47 & 0.08\% & 2745 & -3.06 &  & 15.98 & 12.27\% & 21600 \\
2000\_0.25 & 32.71 & 10 & 1.63 &  & 32.26 & 32.25 & 0.02\% & 4701 & 0.23 &  & 32.19 & 2.11\% & 21600 \\
2000\_0.5 & 31.02 & 21 & 0.52 &  & 30.44 & 30.41 & 0.07\% & 10567 & -1.38 &  & 30.86 & 9.33\% & 21600 \\
2000\_0.75 & 30.33 & 28 & -5.57 &  & 29.91 & 29.88 & 0.07\% & 10805 & -6.89 &  & 32.12 & 13.84\% & 21600 \\
3000\_0.25 & 48.44 & 23 & 1.31 &  & 47.75 & 47.71 & 0.05\% & 3414 & -0.13 &  & 47.81 & 3.70\% & 21600 \\
3000\_0.5 & 45.97 & 59 & -0.76 &  & 45.43 & 45.39 & 0.08\% & 7602 & -1.92 &  & 46.32 & 9.48\% & 21600 \\
3000\_0.75 & 45.09 & 67 & -6.83 &  & 44.92 & 44.89 & 0.07\% & 4578 & -7.17 &  & 48.39 & 13.96\% & 21600 \\
4000\_0.25 & 63.32 & 58 & 1.90 &  & 62.44 & 62.41 & 0.03\% & 4005 & 0.48 &  & 62.14 & 3.03\% & 21600 \\
4000\_0.5 & 60.26 & 108 & -1.24 &  & 59.86 & 59.77 & 0.12\% & 6870 & -1.89 &  & 61.02 & 9.09\% & 21600 \\
4000\_0.75 & 59.07 & 124 & -5.29 &  & 58.91 & 58.86 & 0.12\% & 4364 & -5.54 &  & 62.37 & 11.53\% & 21600 \\
5000\_0.25 & 78.39 & 106 & 1.35 &  & 77.43 & 77.39 & 0.04\% & 5666 & 0.11 &  & 77.34 & 3.79\% & 21600 \\
5000\_0.5 & 74.69 & 180 & -2.57 &  & 74.37 & 74.34 & 0.05\% & 7181 & -2.98 &  & 76.66 & 9.84\% & 21600 \\
5000\_0.75 & 73.36 & 188 & -8.16 &  & 73.15 & 73.04 & 0.19\% & 5919 & -8.43 &  & 79.88 & 13.89\% & 21600 \\ \hline
\end{tabular}%
}
\end{table}

\begin{table}[H]
\centering
\caption{Results for SS-H-NDP small instances}
\label{tab:bench-small-hub}
\resizebox{\textwidth}{!}{%
\begin{tabular}{@{}lrrrrrrrrrrrrr@{}}
\toprule
 & \multicolumn{3}{c}{Construction} & \multicolumn{1}{l}{} & \multicolumn{5}{c}{ALNS} & \multicolumn{1}{l}{} & \multicolumn{3}{c}{Gurobi} \\ \cmidrule(lr){2-4} \cmidrule(lr){6-10} \cmidrule(l){12-14} 
\multicolumn{1}{c}{Instance} & \multicolumn{1}{c}{objective} & \multicolumn{1}{c}{time(s)} & \multicolumn{1}{c}{\%} & \multicolumn{1}{c}{} & \multicolumn{1}{c}{mean} & \multicolumn{1}{c}{best} & \multicolumn{1}{c}{std.} & \multicolumn{1}{c}{time(s)} & \multicolumn{1}{c}{\%} & \multicolumn{1}{c}{} & \multicolumn{1}{c}{objective} & \multicolumn{1}{c}{MIPGAP} & \multicolumn{1}{l}{time(s)} \\ \midrule
100\_0.25\_1 & 1.049 & 0.16 & 0.22 &  & 1.047 & 1.047 & 0.00\% & 143 & 0.00 &  & 1.047 & 0.00\% & 34 \\
100\_0.5\_1 & 1.023 & 0.23 & 1.11 &  & 1.013 & 1.013 & 0.00\% & 193 & 0.18 &  & 1.011 & 0.34\% & 10800 \\
100\_0.75\_1 & 1.015 & 0.23 & 1.64 &  & 1.004 & 1.003 & 0.04\% & 186 & 0.55 &  & 0.999 & 2.44\% & 10800 \\
100\_0.25\_1.25 & 1.068 & 0.13 & 0.23 &  & 1.065 & 1.065 & 0.00\% & 103 & 0.00 &  & 1.065 & 0.00\% & 42 \\
100\_0.5\_1.25 & 1.043 & 0.21 & 1.05 &  & 1.033 & 1.033 & 0.00\% & 164 & 0.10 &  & 1.032 & 0.08\% & 10800 \\
100\_0.75\_1.25 & 1.035 & 0.23 & 1.31 &  & 1.025 & 1.024 & 0.02\% & 182 & 0.26 &  & 1.022 & 2.45\% & 10800 \\
100\_0.25\_1.5 & 1.065 & 0.10 & 0.00 &  & 1.065 & 1.065 & 0.00\% & 38 & 0.00 &  & 1.065 & 0.00\% & 35 \\
100\_0.5\_1.5 & 1.061 & 0.26 & 0.76 &  & 1.055 & 1.055 & 0.00\% & 152 & 0.20 &  & 1.053 & 0.10\% & 10800 \\
100\_0.75\_1.5 & 1.056 & 0.23 & 1.24 &  & 1.045 & 1.045 & 0.04\% & 184 & 0.20 &  & 1.043 & 2.05\% & 10800 \\
200\_0.25\_1 & 2.124 & 0.47 & 0.39 &  & 2.120 & 2.120 & 0.00\% & 443 & 0.20 &  & 2.116 & 0.00\% & 110 \\
200\_0.5\_1 & 2.058 & 0.58 & 1.65 &  & 2.033 & 2.033 & 0.02\% & 480 & 0.44 &  & 2.024 & 0.65\% & 10800 \\
200\_0.75\_1 & 2.015 & 0.90 & 1.77 &  & 1.995 & 1.994 & 0.02\% & 559 & 0.73 &  & 1.980 & 3.44\% & 10800 \\
200\_0.25\_1.25 & 2.162 & 0.34 & 0.32 &  & 2.156 & 2.156 & 0.00\% & 224 & 0.03 &  & 2.155 & 0.00\% & 94 \\
200\_0.5\_1.25 & 2.105 & 0.59 & 1.39 &  & 2.080 & 2.080 & 0.01\% & 485 & 0.20 &  & 2.076 & 0.51\% & 10800 \\
200\_0.75\_1.25 & 2.062 & 0.70 & -0.63 &  & 2.041 & 2.041 & 0.02\% & 458 & -1.65 &  & 2.075 & 8.60\% & 10800 \\
200\_0.25\_1.5 & 2.189 & 0.34 & 1.54 &  & 2.156 & 2.156 & 0.00\% & 223 & 0.00 &  & 2.156 & 0.01\% & 94 \\
200\_0.5\_1.5 & 2.147 & 0.66 & 1.11 &  & 2.129 & 2.129 & 0.01\% & 445 & 0.26 &  & 2.123 & 0.47\% & 10800 \\
200\_0.75\_1.5 & 2.103 & 0.70 & -2.49 &  & 2.081 & 2.081 & 0.00\% & 458 & -3.48 &  & 2.156 & 15.82\% & 10800 \\
300\_0.25\_1 & 3.161 & 0.95 & 0.48 &  & 3.154 & 3.154 & 0.01\% & 737 & 0.27 &  & 3.146 & 0.00\% & 4981 \\
300\_0.5\_1 & 3.044 & 0.98 & 1.11 &  & 3.015 & 3.014 & 0.01\% & 895 & 0.14 &  & 3.010 & 0.60\% & 10800 \\
300\_0.75\_1 & 2.975 & 1.01 & -0.91 &  & 2.934 & 2.933 & 0.03\% & 959 & -2.28 &  & 3.002 & 14.79\% & 10800 \\
300\_0.25\_1.25 & 3.221 & 0.91 & 0.19 &  & 3.216 & 3.216 & 0.01\% & 598 & 0.05 &  & 3.215 & 0.00\% & 418 \\
300\_0.5\_1.25 & 3.119 & 1.10 & 0.85 &  & 3.097 & 3.097 & 0.01\% & 805 & 0.14 &  & 3.093 & 0.65\% & 10800 \\
300\_0.75\_1.25 & 3.055 & 1.23 & -2.19 &  & 3.020 & 3.019 & 0.03\% & 895 & -3.31 &  & 3.124 & 17.53\% & 10800 \\
300\_0.25\_1.5 & 3.280 & 0.91 & 1.74 &  & 3.223 & 3.223 & 0.00\% & 598 & 0.00 &  & 3.223 & 0.00\% & 352 \\
300\_0.5\_1.5 & 3.190 & 1.10 & 0.83 &  & 3.168 & 3.168 & 0.02\% & 807 & 0.14 &  & 3.164 & 0.62\% & 10800 \\
300\_0.75\_1.5 & 3.126 & 1.19 & -3.03 &  & 3.090 & 3.089 & 0.05\% & 868 & -4.14 &  & 3.224 & 19.42\% & 10800 \\
400\_0.25\_1 & 4.149 & 1.47 & 0.66 &  & 4.127 & 4.126 & 0.02\% & 1146 & 0.13 &  & 4.122 & 0.04\% & 10800 \\
400\_0.5\_1 & 3.984 & 1.49 & -0.77 &  & 3.933 & 3.932 & 0.04\% & 1354 & -2.03 &  & 4.015 & 9.89\% & 10800 \\
400\_0.75\_1 & 3.898 & 1.73 & -0.34 &  & 3.832 & 3.831 & 0.02\% & 1559 & -2.03 &  & 3.912 & 15.84\% & 10800 \\
400\_0.25\_1.25 & 4.256 & 1.25 & 0.91 &  & 4.235 & 4.235 & 0.00\% & 662 & 0.39 &  & 4.218 & 0.00\% & 514 \\
400\_0.5\_1.25 & 4.085 & 1.75 & -2.25 &  & 4.039 & 4.038 & 0.02\% & 1287 & -3.33 &  & 4.179 & 12.37\% & 10800 \\
400\_0.75\_1.25 & 3.996 & 2.03 & -2.05 &  & 3.942 & 3.940 & 0.05\% & 1434 & -3.37 &  & 4.079 & 18.43\% & 10800 \\
400\_0.25\_1.5 & 4.311 & 1.11 & 1.81 &  & 4.235 & 4.235 & 0.00\% & 582 & 0.00 &  & 4.235 & 0.00\% & 708 \\
400\_0.5\_1.5 & 4.181 & 1.74 & -1.27 &  & 4.136 & 4.136 & 0.01\% & 1279 & -2.33 &  & 4.235 & 12.71\% & 10800 \\
400\_0.75\_1.5 & 4.092 & 1.98 & -3.37 &  & 4.038 & 4.036 & 0.04\% & 1398 & -4.66 &  & 4.235 & 20.86\% & 10800 \\
500\_0.25\_1 & 5.276 & 2.39 & 0.81 &  & 5.239 & 5.238 & 0.02\% & 1741 & 0.11 &  & 5.233 & 0.04\% & 10800 \\
500\_0.5\_1 & 5.063 & 2.58 & -1.58 &  & 5.023 & 5.022 & 0.02\% & 1844 & -2.36 &  & 5.144 & 12.85\% & 10800 \\
500\_0.75\_1 & 4.964 & 2.94 & -1.54 &  & 4.892 & 4.889 & 0.08\% & 2511 & -2.97 &  & 5.042 & 18.48\% & 10800 \\
500\_0.25\_1.25 & 5.412 & 2.35 & 0.71 &  & 5.375 & 5.374 & 0.01\% & 1711 & 0.02 &  & 5.374 & 0.01\% & 10800 \\
500\_0.5\_1.25 & 5.200 & 2.61 & -3.44 &  & 5.160 & 5.159 & 0.01\% & 1859 & -4.18 &  & 5.385 & 15.87\% & 10800 \\
500\_0.75\_1.25 & 5.121 & 3.35 & -4.90 &  & 5.050 & 5.048 & 0.03\% & 2201 & -6.22 &  & 5.385 & 23.27\% & 10800 \\
500\_0.25\_1.5 & 5.385 & 1.66 & 0.00 &  & 5.385 & 5.385 & 0.00\% & 596 & 0.00 &  & 5.385 & 0.00\% & 1188 \\
500\_0.5\_1.5 & 5.336 & 2.51 & -0.91 &  & 5.295 & 5.295 & 0.01\% & 1835 & -1.67 &  & 5.385 & 14.95\% & 10800 \\
500\_0.75\_1.5 & 5.258 & 3.30 & -2.37 &  & 5.186 & 5.183 & 0.04\% & 2175 & -3.69 &  & 5.385 & 22.66\% & 10800 \\ \bottomrule
\end{tabular}%
}
\end{table}

\begin{table}[H]
\centering
\caption{Results for SS-H-NDP large instances}
\label{tab:bench-large-hub}
\resizebox{\textwidth}{!}{%
\begin{tabular}{lrrrrrrrrrrrrr}
\hline
 & \multicolumn{3}{c}{Construction} & \multicolumn{1}{l}{} & \multicolumn{5}{c}{ALNS} & \multicolumn{1}{l}{} & \multicolumn{3}{c}{Gurobi} \\ \cline{2-4} \cline{6-10} \cline{12-14} 
\multicolumn{1}{c}{Instance} & \multicolumn{1}{c}{objective} & \multicolumn{1}{c}{time(s)} & \multicolumn{1}{c}{\%} & \multicolumn{1}{c}{} & \multicolumn{1}{c}{mean} & \multicolumn{1}{c}{best} & \multicolumn{1}{c}{std.} & \multicolumn{1}{c}{time(s)} & \multicolumn{1}{c}{\%} & \multicolumn{1}{c}{} & \multicolumn{1}{c}{objective} & \multicolumn{1}{c}{MIPGAP} & \multicolumn{1}{l}{time(s)} \\ \hline
1000\_0.25\_1 & 19.015 & 11 & -0.26 &  & 18.889 & 18.885 & 0.03\% & 1071 & -0.92 &  & 19.064 & 7.00\% & 21600 \\
1000\_0.5\_1 & 18.338 & 18 & -2.48 &  & 18.161 & 18.152 & 0.03\% & 1416 & -3.42 &  & 18.805 & 17.85\% & 21600 \\
1000\_0.75\_1 & 17.994 & 21 & -1.88 &  & 17.791 & 17.774 & 0.05\% & 2185 & -2.98 &  & 18.338 & 19.87\% & 21600 \\
1000\_0.25\_1.25 & 19.305 & 11 & -2.32 &  & 19.178 & 19.172 & 0.03\% & 1045 & -2.96 &  & 19.763 & 9.73\% & 21600 \\
1000\_0.5\_1.25 & 18.664 & 14 & -2.22 &  & 18.520 & 18.511 & 0.05\% & 1063 & -2.97 &  & 19.088 & 18.71\% & 21600 \\
1000\_0.75\_1.25 & 18.377 & 21 & -3.61 &  & 18.214 & 18.198 & 0.06\% & 1891 & -4.47 &  & 19.065 & 22.72\% & 21600 \\
2000\_0.25\_1 & 37.354 & 38 & -2.32 &  & 37.050 & 37.034 & 0.03\% & 3518 & -3.12 &  & 38.242 & 12.77\% & 21600 \\
2000\_0.5\_1 & 36.136 & 72 & -3.77 &  & 35.723 & 35.714 & 0.02\% & 7130 & -4.86 &  & 37.550 & 21.07\% & 21600 \\
2000\_0.75\_1 & 35.626 & 107 & -38.79 &  & 35.287 & 35.257 & 0.07\% & 10699 & -39.37 &  & 58.205 & 51.33\% & 21600 \\
2000\_0.25\_1.25 & 38.044 & 36 & -2.51 &  & 37.734 & 37.718 & 0.03\% & 3568 & -3.31 &  & 39.025 & 13.97\% & 21600 \\
2000\_0.5\_1.25 & 36.866 & 59 & -5.53 &  & 36.566 & 36.548 & 0.04\% & 4063 & -6.30 &  & 39.025 & 23.62\% & 21600 \\
2000\_0.75\_1.25 & 36.437 & 81 & \multicolumn{1}{c}{-} &  & 36.150 & 36.140 & 0.03\% & 6442 & \multicolumn{1}{c}{-} &  & \multicolumn{1}{c}{-} & \multicolumn{1}{c}{-} & 21600 \\
3000\_0.25\_1 & 55.859 & 87 & -4.88 &  & 55.426 & 55.415 & 0.01\% & 2048 & -5.62 &  & 58.726 & 16.57\% & 21600 \\
3000\_0.5\_1 & 54.172 & 214 & -34.69 &  & 53.707 & 53.655 & 0.07\% & 5999 & -35.25 &  & 82.942 & 46.26\% & 21600 \\
3000\_0.75\_1 & 53.549 & 300 & \multicolumn{1}{c}{-} &  & 53.268 & 53.212 & 0.07\% & 8728 & \multicolumn{1}{c}{-} &  & \multicolumn{1}{c}{-} & \multicolumn{1}{c}{-} & 21600 \\
3000\_0.25\_1.25 & 56.962 & 79 & -3.00 &  & 56.515 & 56.503 & 0.02\% & 2007 & -3.77 &  & 58.726 & 15.83\% & 21600 \\
3000\_0.5\_1.25 & 55.372 & 180 & -36.82 &  & 54.941 & 54.927 & 0.02\% & 3421 & -37.32 &  & 87.648 & 50.29\% & 21600 \\
3000\_0.75\_1.25 & 54.808 & 233 & \multicolumn{1}{c}{-} &  & 54.554 & 54.520 & 0.08\% & 5277 & \multicolumn{1}{c}{-} &  & \multicolumn{1}{c}{-} & \multicolumn{1}{c}{-} & 21600 \\
4000\_0.25\_1 & 74.028 & 185 & -4.90 &  & 73.467 & 73.441 & 0.04\% & 1680 & -5.62 &  & 77.841 & 17.48\% & 21600 \\
4000\_0.5\_1 & 71.935 & 441 & \multicolumn{1}{c}{-} &  & 71.531 & 71.503 & 0.04\% & 6859 & \multicolumn{1}{c}{-} &  & \multicolumn{1}{c}{-} & \multicolumn{1}{c}{-} & 21600 \\
4000\_0.75\_1 & 71.095 & 588 & \multicolumn{1}{c}{-} &  & 70.989 & 70.966 & 0.03\% & 7956 & \multicolumn{1}{c}{-} &  & \multicolumn{1}{c}{-} & \multicolumn{1}{c}{-} & 21600 \\
4000\_0.25\_1.25 & 75.579 & 168 & -2.91 &  & 75.058 & 75.036 & 0.02\% & 1795 & -3.58 &  & 77.841 & 16.97\% & 21600 \\
4000\_0.5\_1.25 & 73.534 & 347 & \multicolumn{1}{c}{-} &  & 73.224 & 73.205 & 0.02\% & 4372 & \multicolumn{1}{c}{-} &  & \multicolumn{1}{c}{-} & \multicolumn{1}{c}{-} & 21600 \\
4000\_0.75\_1.25 & 72.884 & 445 & \multicolumn{1}{c}{-} &  & 72.779 & 72.734 & 0.05\% & 5951 & \multicolumn{1}{c}{-} &  & \multicolumn{1}{c}{-} & \multicolumn{1}{c}{-} & 21600 \\
5000\_0.25\_1 & 91.993 & 331 & -5.25 &  & 91.347 & 91.308 & 0.04\% & 2276 & -5.92 &  & 97.092 & 18.76\% & 21600 \\
5000\_0.5\_1 & 89.453 & 796 & \multicolumn{1}{c}{-} &  & 89.103 & 89.060 & 0.03\% & 8499 & \multicolumn{1}{c}{-} &  & \multicolumn{1}{c}{-} & \multicolumn{1}{c}{-} & 21600 \\
5000\_0.75\_1 & 88.608 & 932 & \multicolumn{1}{c}{-} &  & 88.438 & 88.380 & 0.07\% & 9902 & \multicolumn{1}{c}{-} &  & \multicolumn{1}{c}{-} & \multicolumn{1}{c}{-} & 21600 \\
5000\_0.25\_1.25 & 93.964 & 301 & -4.44 &  & 93.290 & 93.250 & 0.03\% & 2193 & -5.12 &  & 98.328 & 19.67\% & 21600 \\
5000\_0.5\_1.25 & 91.556 & 630 & \multicolumn{1}{c}{-} &  & 91.294 & 91.227 & 0.06\% & 6323 & \multicolumn{1}{c}{-} &  & \multicolumn{1}{c}{-} & \multicolumn{1}{c}{-} & 21600 \\
5000\_0.75\_1.25 & 90.882 & 798 & \multicolumn{1}{c}{-} &  & 90.697 & 90.673 & 0.02\% & 7590 & \multicolumn{1}{c}{-} &  & \multicolumn{1}{c}{-} & \multicolumn{1}{c}{-} & 21600 \\ \hline
\end{tabular}%
}
\end{table}

\clearpage

\section{Flat model for the sequential planning model}
\label{app:flat_model}

\begin{align}
     \min \quad \sum\limits_{a \in \mathscr{A}^{\text{PH}}} f_{a} y_{a}
     + \sum\limits_{a\in \mathscr{A}^{\text{PH}}} \sum\limits_{k \in \mathscr{K}} c_a^k x_a^k
     + \sum\limits_{i \in \mathscr{H}^{\text{PH}}} c_i z_i \label{eq:flat_objective}
\end{align}
\begin{align}
\textrm{s.t.}
\quad \sum\limits_{a \in \mathscr{A}^{\text{PH}+}_{i}} x_{a}^k
    - \sum\limits_{a \in \mathscr{A}^{\text{PH}-}_{i}} x_{a}^k & = \begin{cases}
    q^k, & \text{if $i = O(k)$},\\
    -q^k, & \text{if $i = D(k)$},\\
    0, & \text{otherwise},\\
  \end{cases} & i \in \mathscr{N}^{\text{PH}},\, k \in \mathscr{K} \label{eq:flat_flow}\\
\sum\limits_{k \in \mathscr{K}} x_a^k & \leq u_a y_{a}
    & a \in \mathscr{A}^{\text{PH}} \label{eq:flat_linking}\\
\sum\limits_{k \in \mathscr{K}} x_{a_i}^k & \leq M z_{i}
    & a_i \in \mathscr{A}^{\text{PH}}_{\mathscr{L}},\, i \in \mathscr{H}^{\text{PH}} \label{eq:flat_access}\\
\sum\limits_{k \in \mathscr{K}} x_{a_j}^k & \leq M z_{j}
    & a_j \in \mathscr{A}^{\text{PH}}_{\mathscr{L}},\, j \in \mathscr{H}^{\text{PH}} \label{eq:flat_egress}\\
x_a^k & \geq 0 & a \in \mathscr{A}^{\text{PH}},\, k \in \mathscr{K} \label{eq:flat_flowvar}\\
y_{a} & \in \mathbf{Z_+} & a \in \mathscr{A}^{\text{PH}} \label{eq:flat_servicevar}\\
z_{i} & \in \{0,1\} & i \in \mathscr{H}^{\text{PH}} \label{eq:flat_hubvar}
\end{align}

\clearpage

\section{Price of sequentiality for the managerial experiments for small and large instances in Section \ref{subsec:managerial}}

\begin{center}
\small
\captionof{table}{Price of sequentiality per instance, small network}
\label{tab:pos-instances-small}
\begin{tabular}{@{}lr@{}}
\toprule
Instance & PoS (\%) \\ \midrule
300\_0.25\_1 & 1.16 \\
300\_0.5\_1 & 0.88 \\
300\_0.75\_1 & 0.67 \\
\midrule
300\_0.25\_1.25 & 1.06 \\
300\_0.5\_1.25 & 0.47 \\
300\_0.75\_1.25 & 0.32 \\
\midrule
300\_0.25\_1.5 & 3.79 \\
300\_0.5\_1.5 & 1.20 \\
300\_0.75\_1.5 & 1.10 \\
\midrule
500\_0.25\_1 & 0.32 \\
500\_0.5\_1 & $-$0.28 \\
500\_0.75\_1 & $-$0.07 \\
\midrule
500\_0.25\_1.25 & 1.19 \\
500\_0.5\_1.25 & 0.56 \\
500\_0.75\_1.25 & 0.36 \\
\midrule
500\_0.25\_1.5 & 3.18 \\
500\_0.5\_1.5 & 0.54 \\
500\_0.75\_1.5 & 0.54 \\ \bottomrule
\end{tabular}
\end{center}

\begin{center}
\small
\captionof{table}{Price of sequentiality per instance, large network}
\label{tab:pos-instances-large}
\begin{tabular}{@{}lr@{}}
\toprule
Instance & PoS (\%) \\ \midrule
3000\_0.25\_1 & 1.62 \\
3000\_0.5\_1 & 0.54 \\
3000\_0.75\_1 & $-$0.04 \\
\midrule
3000\_0.25\_1.25 & 2.00 \\
3000\_0.5\_1.25 & 0.80 \\
3000\_0.75\_1.25 & 0.37 \\
\midrule
5000\_0.25\_1 & 1.14 \\
5000\_0.5\_1 & 0.30 \\
5000\_0.75\_1 & $-$0.03 \\
\midrule
5000\_0.25\_1.25 & 1.63 \\
5000\_0.5\_1.25 & 0.55 \\
5000\_0.75\_1.25 & 0.19 \\ \bottomrule
\end{tabular}
\end{center}

\clearpage

\section{Integrated station networks for Section \ref{subsec:managerial}}
\label{app:station_plots}

This appendix contains all the station plots for all instances considered in Section \ref{subsec:managerial}. Each blue marker denotes the stations that were upgraded in $\mathrm{TW}=0.25$, and orange markers denote the stations that were upgraded in addition to it. The bold edges connect two opened
stations, while the gray edges show the remaining candidate rail network. A panel with no colored markers indicates a configuration in which no station is opened and all commodities are routed directly.

\input{fig_app_small_K300}
\input{fig_app_small_K500}
\input{fig_app_medium_K3000}
\input{fig_app_medium_K5000}

\section{Comparison of station decisions from Gurobi and our heuristic }
\label{app:station_table}

\begin{table}[H]
\centering
\caption{optimal and heuristic station upgrade decisions for some small instances }
\label{tab:upgrade_decisions}
\begin{tabular}{@{}lrr@{}}
\toprule
Instance & \multicolumn{1}{c}{stations\_heuristic} & \multicolumn{1}{c}{stations\_exact} \\ \midrule
100\_0.25\_1 & {[}4, 14, 24, 29, 34, 39, 44{]} & {[}4, 14, 24, 29, 34, 39, 44{]} \\
100\_0.5\_1 & {[}4, 14, 24, 29, 34, 39, 44, 49{]} & {[}4, 14, 24, 29, 34, 39, 44, 49{]} \\
100\_0.25\_1.25 & {[}{]} & {[}{]} \\
100\_0.5\_1.25 & {[}4, 14, 24, 29, 34, 39, 44{]} & {[}4, 14, 24, 29, 34, 39, 44{]} \\
100\_0.25\_1.5 & {[}{]} & {[}{]} \\
100\_0.5\_1.5 & {[}4, 14, 24, 29, 34, 39{]} & {[}4, 14, 24, 29, 34, 39, 44{]} \\
200\_0.25\_1 & {[}4, 14, 29, 34, 39, 44, 49{]} & {[}4, 14, 24, 29, 34, 39, 44{]} \\
200\_0.5\_1 & {[}4, 14, 24, 29, 34, 39, 44{]} & {[}4, 14, 24, 29, 34, 39, 44, 49{]} \\
200\_0.25\_1.25 & {[}{]} & {[}14, 29, 34, 39{]} \\
200\_0.5\_1.25 & {[}4, 14, 24, 29, 34, 39, 44{]} & {[}4, 14, 24, 29, 34, 39, 44{]} \\
200\_0.25\_1.5 & {[}{]} & {[}{]} \\
200\_0.5\_1.5 & {[}4, 14, 24, 29, 34, 39{]} & {[}4, 14, 24, 29, 34, 39, 44{]} \\
300\_0.25\_1 & {[}4, 14, 24, 29, 34, 39{]} & {[}4, 14, 24, 29, 34, 39, 44{]} \\
300\_0.5\_1 & {[}4, 14, 24, 29, 34, 39, 44{]} & {[}4, 14, 24, 29, 34, 39, 44{]} \\
300\_0.25\_1.25 & {[}4, 14, 29, 34, 39{]} & {[}4, 14, 29, 34, 39{]} \\
300\_0.5\_1.25 & {[}4, 14, 24, 29, 34, 39{]} & {[}4, 14, 24, 29, 34, 39, 44{]} \\
300\_0.25\_1.5 & {[}{]} & {[}{]} \\
300\_0.5\_1.5 & {[}4, 14, 24, 29, 34, 39{]} & {[}4, 14, 24, 29, 34, 39{]} \\
400\_0.25\_1 & {[}4, 14, 24, 29, 34, 39{]} & {[}4, 14, 24, 29, 34, 39, 44{]} \\
400\_0.25\_1.25 & {[}{]} & {[}14, 24, 29, 34, 39{]} \\
400\_0.25\_1.5 & {[}{]} & {[}{]} \\
500\_0.25\_1 & {[}4, 14, 24, 29, 34, 39{]} & {[}4, 14, 24, 29, 34, 39, 44{]} \\
500\_0.25\_1.25 & {[}4, 14, 24, 29, 34, 39{]} & {[}4, 14, 24, 29, 34, 39{]} \\
500\_0.25\_1.5 & {[}{]} & {[}{]} \\ \bottomrule
\end{tabular}
\end{table}






\end{document}